\documentclass[11pt, letterpaper]{amsart}
\usepackage[T1]{fontenc}
\usepackage{lmodern}
\usepackage[expansion=false]{microtype}
\usepackage{amsmath,amssymb,amsthm,needspace}
\usepackage[unicode,bookmarksnumbered,hidelinks]{hyperref}
\hypersetup{pdftitle={Deformation finiteness for Calabi-Yau threefolds with reducible cup cubic}}
\newtheorem{theorem}{Theorem}[section]
\newtheorem{proposition}[theorem]{Proposition}
\newtheorem{lemma}[theorem]{Lemma}
\theoremstyle{definition}
\newtheorem{definition}[theorem]{Definition}
\newtheorem{example}[theorem]{Example}
\allowdisplaybreaks[1]
\title[Boundedness of Calabi--Yau threefolds]{Boundedness of Calabi--Yau threefolds I: Reducible cup cubic cases}
\author{Mu-Lin Li}
\address{School of Mathematics, Hunan University, Changsha, China}
\email{mulin@hnu.edu.cn}

\thanks{\textbf{2020 Mathematics Subject Classification}:14J32, 14D06, 14E30}
\thanks{\textbf{Keywords}:Calabi--Yau threefold, cup product, deformation type, movable cone, divisorial contraction}
\date{}
\begin{document}
\lefthyphenmin=3
\righthyphenmin=3
\begin{abstract}
This is the first in a series of three papers on the boundedness of
Calabi--Yau threefolds with fixed underlying manifold. Let $M$ be a
closed oriented simply connected smooth six-manifold with
${b_2(M)\ge3}$. We prove that if the cup cubic of $M$ is
geometrically reducible, then $M$ supports only finitely many
unpolarized deformation types of strict Calabi--Yau threefolds.
More generally, for simply connected threefolds it suffices to fix
the integral divisor lattice, its geometrically reducible cup cubic
and the second Chern functional.
\end{abstract}
\maketitle
\section{Introduction}

The cup product on a closed oriented six-manifold induces an integral
cubic form on its second cohomology. For a smooth Calabi--Yau
threefold this cubic encodes the volumes of ample integral divisors,
yet the ample cone may vary with the complex structure. Wilson asked
whether the cubic, together with the linear form determined by the
second Chern class, determines a simply connected Calabi--Yau
threefold up to a bounded family. He settled this question in Picard
number two \cite[Theorem~0.3]{Wilson}; here we treat geometrically
reducible cubics in arbitrary Picard number.

\begin{definition}\label{def:components}
A \emph{strict Calabi--Yau threefold} is a smooth connected projective
complex threefold $X$ with $K_X\simeq\mathcal O_X$ and
$H^1(X,\mathcal O_X)=H^2(X,\mathcal O_X)=0$.
A \emph{deformation type} is an equivalence class under the relation
generated by biholomorphisms and by passage between fibres of a proper
holomorphic submersion over a connected complex manifold all of whose
fibres are strict Calabi--Yau threefolds. For a closed oriented smooth
six-manifold $M$, let $\mathcal C(M)$ be the set of types represented
by such $X$ admitting an orientation-preserving diffeomorphism from
$M$, with $X$ given its complex orientation. 
\end{definition}

We use \emph{deformation component} in this sense throughout.
The Bogomolov--Tian--Todorov theorem provides smooth local deformation
spaces \cite{Tian}, and a sufficiently small connected Kuranishi
neighbourhood lies in a single such component, as explained in
Section~\ref{sec:prelim}. Simple connectivity is an additional
hypothesis; it is preserved under smooth proper deformation.

Write $L_M=H^2(M,\mathbb Z)/\mathrm{torsion}$ and
$F_M(x)=\langle x^3,[M]\rangle$. An \emph{integral cup cubic} on a
free abelian group $L$ is the diagonal $F(x)=\mu(x,x,x)$ of a
symmetric integral trilinear form $\mu$. A nonzero cubic is called
\emph{geometrically reducible} if, over $\mathbb C$, it is a product
of homogeneous forms of positive degree; in particular, its linear
factors need not be defined over $\mathbb Q$.

\begin{theorem}[cf. Theorem \ref{main-thm}]\label{thm:intro-reducible}
Let $M$ be a closed oriented simply connected smooth six-manifold
with ${b_2(M)\ge3}$. If $F_M$ is geometrically reducible, then
$\mathcal C(M)$ is finite.

More generally, fix a free integral lattice $L$ of rank $r\ge3$,
a geometrically reducible cup cubic $F$ on $L$ and a second Chern
functional $c\in L^\vee$. Then the simply connected strict
Calabi--Yau threefolds realizing $(L,F,c)$ have only finitely many
deformation types. If $r\ge4$ and $F=\ell Q$ with
$Q|_{\ker\ell}$ nondegenerate, it suffices to fix $(L,F)$.
\end{theorem}

A \emph{marking} is a lattice isomorphism
$\phi:H^2(X,\mathbb Z)/\mathrm{torsion}\to L$.
It realizes $(L,F,c)$ if
\[
 F(\phi x)=\int_X x^3,\qquad c(\phi x)=\int_X c_2(T_X)\smile x
\]
for all $x$. When only $(L,F)$ is prescribed, only the first equality
is required. A change of marking may be any lattice automorphism
preserving the prescribed data; it need not be induced by an
automorphism of the threefold. Each unmarked deformation type is
counted once.

\begin{example}\label{ex:split-secant}
Let $M$ be the oriented smooth six-manifold underlying a smooth
hypersurface of multidegree $(2,2,3)$ in
$\mathbb P^1\times\mathbb P^1\times\mathbb P^2$. By adjunction its
canonical bundle is trivial. The Lefschetz hyperplane theorem
identifies the fundamental group and the second cohomology with those
of the ambient product, so $M$ is simply connected and the restricted
hyperplane classes $A,B,C$ form an integral basis. The vanishing in
Definition~\ref{def:components} follows from Lefschetz and the Hodge
decomposition. Multiplication by $2A+2B+3C$ in the ambient
intersection ring gives
\[
  F_M(xA+yB+zC)=6z\bigl(3xy+(x+y)z\bigr).
\]
The residual conic is smooth and meets $z=0$ in two rational points.
Theorem~\ref{thm:intro-reducible} therefore applies to every strict
structure on the oriented smooth manifold $M$.
\end{example}

The relevant invariant of a linear factor is the restriction of the
residual quadratic form to its kernel. For a realization of $F$, let
$h$ be an ample class and put $q_h(x,y)=\mu(h,x,y)$. All of
$H^2(X,\mathbb R)$ is of type $(1,1)$, and Hard Lefschetz together
with the Hodge index theorem gives $q_h$ signature $(1,r-1)$. In
particular there is no nonzero vector $v$ with $\mu(v,-,-)=0$, even
over $\mathbb C$.

\begin{proposition}\label{prop:intro-classes}
Suppose the geometrically reducible cubic $F$ in
Theorem~\ref{thm:intro-reducible} has a realization. Exactly one
of the following factorizations occurs.
\begin{enumerate}
\item $F$ has three geometric linear factors. Then $r=3$, the
factors are independent and real up to scaling, and the orbit
sizes of their projective classes under the Galois action over
$\mathbb Q$ are $1+1+1$, $1+2$ or $3$.
\item $F=sQ_0$ has a unique geometric linear factor. One may take
$s$ primitive integral and $Q_0$ rational and geometrically
irreducible. Choose the sign so that $s(h)>0$. On $V=\ker s$,
the form $Q=Q_0|_V$ is negative definite, negative semidefinite
of corank one, or nondegenerate of signature $(1,r-2)$.
\end{enumerate}
\end{proposition}

\begin{proof}
The irreducible factors over $\overline{\mathbb Q}$ remain
irreducible over $\mathbb C$, since the existence of a factorization
of prescribed degrees is expressed by polynomial equations in the
coefficients and a nonempty solution set over $\mathbb C$ contains a
point over $\overline{\mathbb Q}$ by the Nullstellensatz. The only
partitions of three into at least two positive degrees are $1+1+1$
and $1+2$.

In the first case any common kernel vector annihilates the
polarization in one slot. The common kernel is therefore zero,
forcing $r=3$ and independence; the same argument excludes repeated
factors. A nonreal projective factor would come with its conjugate,
and using their real and imaginary parts as coordinates would exhibit
$F=s(u^2+v^2)$ in real coordinates after rescaling $s$. Since
$F(h)>0$, this would force $s(h)>0$ and $q_h$ positive definite on
the two-plane $s=0$, a contradiction. The Galois group permutes the
three projective factors, giving the stated orbit sizes.

In the second case the Galois group fixes the unique linear factor up
to scalars. Normalizing one coefficient to one makes all coefficients
rational; clearing denominators and removing the common divisor gives
$s$, and division gives $Q_0$ over $\mathbb Q$. The sign of $s$ is
constant on the ample cone, since the cone is connected and $F$ is
positive there. We treat the two choices of orientation separately.
With $B_{Q_0}$ denoting the symmetric bilinear form satisfying
$B_{Q_0}(x,x)=Q_0(x)$, polarization gives
\begin{equation}\label{eq:intro-restriction}
 3q_h(x,y)=s(h)B_{Q_0}(x,y)\qquad(x,y\in V).
\end{equation}
Take $n$ with $q_h(n,-)=s$, so that $V=n^\perp$. If $q_h(n,n)$ is
positive or negative, removing the line through $n$ gives,
respectively, a negative definite or a Lorentzian restriction. If $n$
is isotropic, it spans the radical of $V$ and $V/\mathbb R n$ is
negative definite, as is seen by completing $n$ to a hyperbolic
plane. Equation~\eqref{eq:intro-restriction} transfers these
alternatives to $Q$.
\end{proof}

For three linear factors, Section~\ref{sec:three-linear} treats all
three Galois actions; in particular a cubic can be irreducible over
$\mathbb Q$ and still fall under the theorem. For a unique linear
factor the following reductions are over $\mathbb Q$, and the lattice
is carried along by each change of coordinates. See also
\cite[\S4]{KW} for the signature constraints.

If $Q$ is degenerate, its radical is a rational line. Choose a
rational complement with coordinates $v$ on which $Q$ is
$-\|v\|^2$, and a coordinate $t$ along the radical. Completing the
square in $v$ gives
\[
 F=s\bigl(-\|v\|^2+s(\lambda t+\nu s)\bigr).
\]
If $\lambda=0$, the $t$-direction annihilates every polarization,
which is impossible. Replacing $t$ by $\lambda t+\nu s$ brings $F$
precisely to the form $s^2t-s\|v\|^2$ treated in
Section~\ref{sec:tangent-full}.

If $Q$ is nondegenerate, we may solve $s(z)=1$ and $B_{Q_0}(z,V)=0$:
starting from any rational lift of $1$, one subtracts a unique vector
of $V$ using the inverse of $B_Q$. Writing $x=s(x)z+v$ gives
\[
 F(x)=s(x)Q(v)+b\,s(x)^3,\qquad b=Q_0(z).
\]
In the negative definite case $F(h)>0$ forces $b>0$ and
Section~\ref{sec:definite} applies. In the indefinite case the
restriction of $3q_E$ to $V$, for a prime $E$, is $s(E)B_Q$; it has
at most one positive eigenvalue by the surface index theorem. If
$r\ge4$, a negative $s(E)$ would give $r-2\ge2$ positive
eigenvalues. This is the reason for the rank threshold in
Section~\ref{sec:split-lorentz}.

In rank three the residual conic is smooth, since a singular plane
conic splits over $\mathbb C$. Its intersection with the line
$s=0$ is the zero scheme of the binary form $Q$. A definite form has
no real zero on the projective line, a form of rank one gives a
double point, and an indefinite form of rank two gives two distinct
real points. In the last case $b\ne0$ by smoothness, and the points
are rational or conjugate over a real quadratic field. Now $s(E)<0$
is compatible with the index bound, and Section~\ref{sec:ternary-secant}
treats both fields of definition and both signs of $b$. For instance,
Example~\ref{ex:split-secant} corresponds to $s=z$, $U=3x+z$,
$V=6y+2z$, and $F=sUV-2s^3$.

The geometric arguments either produce a fibration, to which
\cite[Corollary~1.2]{EFGMS} applies, or bound the cube and the Chern
degree of a big movable integral class as in
\cite[Proposition~1.1]{Wilson}. In the remaining rank-three case,
Section~\ref{sec:polar-escape} confines limits of ample directions to
the Hessian locus. In the remaining positive-$b$ case a rigid prime
then leads, after at most one directed flop, to an elementary
divisorial contraction. The restriction of the limiting polarization
to the pullback plane is nonsingular, and we exploit this using
Riemann--Roch for Weil divisors on the contracted model.

\section{Divisors, boundedness and directed flops}
\label{sec:prelim}

\subsection{Numerical conventions}
The exponential sequence together with the two cohomology vanishings
in Definition~\ref{def:components} identifies $\operatorname{Pic}(X)$
with $H^2(X,\mathbb Z)$. Removing torsion yields the lattice of
numerical divisor classes, since the form given by intersection with
an ample class is nondegenerate. In particular
$\rho(X)=b_2(X)=r$. Write $L_{\mathbb K}=L\otimes_{\mathbb Z}\mathbb K$
for $\mathbb K=\mathbb Q,\mathbb R$ or $\mathbb C$, and
$L^\vee=\operatorname{Hom}(L,\mathbb Z)$. We identify $L_{\mathbb R}$
with $N^1(X)_{\mathbb R}$ and its dual with the space
$N_1(X)_{\mathbb R}$ of numerical curve classes. Rationality always
refers to $L_{\mathbb Q}$, even in real coordinates; a rational ray
is one containing a nonzero rational class.

We abbreviate $\mu(x,y,z)$ to $xyz$, write $c(x)=c_2(X)x$, and put
\[
 q_x(y,z)=xyz,\qquad F(x)=x^3,\qquad
 B_Q(y,z)=\tfrac12\bigl(Q(y+z)-Q(y)-Q(z)\bigr)
\]
for a quadratic form $Q$. Thus $B_Q(y,y)=Q(y)$ and
$\operatorname{Hess}F(x)=6q_x$. We regard $xy$ as the covector
$z\mapsto xyz$; in particular $x^2=0$ means numerical vanishing
against every divisor. For a symmetric form $q$, its radical is
$\{v:q(v,-)=0\}$ and its positive index is the maximal dimension of
a subspace on which it is positive definite. Signatures list the
positive and negative indices, followed, when indicated, by the
nullity. A nondegenerate form of signature $(1,n-1)$ on an
$n$-dimensional space is called Lorentzian.

For ample $h$, the Hodge index theorem gives $q_h$ signature $(1,r-1)$.
A prime divisor is an integral subvariety of codimension one. For a
prime $E$, let $\pi:S\to E$ be a resolution factoring through the
normalization. The projection formula gives
$q_E(x,y)=\pi^*(x|_E)\cdot\pi^*(y|_E)$ on $S$. Thus $q_E$ has
positive index one, even for nonnormal $E$, since $h^2E>0$. Modulo
the radical, each component of the positive cone of such a form has
positive pairing between any two of its vectors; we use this
consequence of the Lorentzian signature repeatedly.

\subsection{Cones and linear systems}
A divisor is nef if it has nonnegative degree on every integral curve;
a rational divisor is semiample if a positive integral multiple is
basepoint free. The numerical dimension of a nef class $A$ is
$\nu(A)=\max\{j: A^jh^{3-j}>0,\ 0\le j\le3\}$ for any ample $h$. For
semiample $A$ this is the dimension of the image of the associated
morphism.

The pseudoeffective cone $\overline{\mathrm{Eff}}(X)$ is the closure
of the cone generated by effective divisors, and its interior is the
big cone. The ample degree $h^2(-)$ is strictly positive on every
nonzero pseudoeffective class: if $h^2D=0$, then
$(h+\epsilon x)^2D\ge0$ for both signs of sufficiently small
$\epsilon$, whence $hxD=0$ for every $x$ and hence $D=0$. Compactness
on the unit sphere shows that $h^2D$ controls a fixed norm of $D$ up
to a constant depending on $X$ and $h$.

For a nonempty complete linear system write $|D|=R+|P|$, where the
coefficient of each prime in $R$ is its minimal multiplicity among all
members. We call $R$ the fixed part and $|P|$ the moving part;
removing $R$ preserves the associated rational map. A system is
\emph{movable} if it has no fixed prime. The \emph{closed movable
cone} $\overline{\mathrm{Mov}}(X)$ is the closure of the cone
generated by integral divisors admitting a movable multiple.
Membership in the closed cone alone carries no assertion about
sections of a specific multiple. We use the divisorial Zariski
decomposition $D=P_\sigma(D)+N_\sigma(D)$ of a pseudoeffective real
class \cite{Boucksom}: its negative part is the finite effective sum
of prime divisors taken with their positive asymptotic
multiplicities, and its positive part lies in
$\overline{\mathrm{Mov}}(X)$ and has the same volume as $D$.

For an integral divisor set
$\operatorname{vol}(D)=\limsup_{m\to\infty}6h^0(X,mD)/m^3$
and extend to real classes by homogeneity and continuity. Because the
inequalities on rational functions are indexed by the same prime
divisors, isomorphisms in codimension one identify the sections of
corresponding integral divisors. If $0\ne P\in\overline{\mathrm{Mov}}(X)$,
then $h^2P>0$ and $hP^2\ge0$; the latter follows by intersecting two
general members of movable systems and passing to a limit. Also $q_P$
has positive index at most one: approximate $P$ by positive rational
combinations of classes with movable multiples, adding a small
rational ample summand. After clearing denominators, the resulting
system is movable and contains a translate of a very ample system, so
it defines a birational map. Bertini gives an integral general
member, and the index bound passes to the limit.

\subsection{Deformations and the two boundedness criteria}
A collection is \emph{bounded} if every member is isomorphic to a
fibre of one of finitely many projective families over schemes of
finite type over $\mathbb C$. A bounded collection of smooth strict
threefolds meets finitely many deformation components: stratify the
parameter schemes for flatness, restrict to the smooth proper loci and
take connected smooth strata. The conditions
$h^1(\mathcal O)=h^2(\mathcal O)=0$ are open there, and the first
Chern class of the relative canonical bundle is locally constant in
the integral local system. Where these vanishings hold, a zero
integral Chern class gives a trivial canonical bundle by the
exponential sequence. This yields the required finite stratification,
so it suffices to find one threefold per deformation component in a
bounded family.

On a small contractible Kuranishi ball the vanishings in degrees one
and two persist by semicontinuity. The relative exponential sequence
together with cohomology and base change identifies the relative
Picard sheaf with the integral second cohomology local system. After
shrinking, each prescribed line bundle extends, the canonical class
stays trivial, and a chosen ample bundle stays ample. We may therefore
deform to a \emph{very general representative} while preserving any
one chosen rational ample ray and the marking. Here \emph{very
general} means outside a countable union of proper analytic subsets.
We include in this count the exceptional loci in Wilson's generic
description of type III contractions \cite[\S2]{Wilson} as well as
the effectivity loci described below. In homogeneous positivity tests
we may replace a rational ample class by a very ample integral
multiple.

A prime $E$ is \emph{rigid non-movable} in Wilson's sense if its class
stays effective under all sufficiently small deformations and no
positive multiple of $E$ is movable \cite[Definition~2.1]{Wilson}. To
obtain the required representatives, use a contractible Stein ball as
above. Every integral class extends there by the exponential sequence
on the total space, using the vanishings and the Leray spectral
sequence. For each such class the locus where it has a nonzero section
is analytic by semicontinuity; discard these loci whenever they are
proper. There are countably many classes, so the complement is dense
by Baire's theorem. Every prime on a remaining fibre stays effective.
If $|mE|$ has positive dimension, its fixed part is $kE$ with $k<m$,
since $mE$ itself is a member; hence $|(m-k)E|$ is movable. Otherwise
$h^0(X,mE)=1$ for every $m\ge1$ and the prime is rigid non-movable.

For completeness, the same equivalence relation results if
intermediate fibres in proper holomorphic submersions of compact
complex threefolds over connected complex manifolds are allowed.
Indeed Li's smooth-limit theorem propagates the K\"ahler property and
the vanishing of the real first Chern class along such a family
\cite[Theorem~1.2]{LiII}. To apply this disc theorem over a connected
manifold base, join the two parameters by a finite chain of
holomorphic discs in coordinate balls. The Hodge numbers are then
locally constant by upper semicontinuity and the constancy of the
Betti numbers in the Hodge decomposition. The integral first Chern
class of the canonical bundle is locally constant in the cohomology
local system. Starting from a strict fibre, the exponential sequence
gives a trivial canonical bundle on every fibre, and $H^{2,0}=0$
gives projectivity by rational approximation of a K\"ahler class.

We shall use two boundedness results. A smooth simply connected
Calabi--Yau threefold carrying a big movable integral divisor $P$
belongs to a bounded family once the two integers $P^3$ and $c(P)$ are
specified \cite[Proposition~1.1]{Wilson}. Smooth simply connected
Calabi--Yau threefolds admitting a fibration also form a bounded
collection \cite[Corollary~1.2]{EFGMS}, where a fibration is a
surjective morphism with connected fibres to a normal projective
variety of dimension one or two. In constructing $P$, we use a single
integer $m$ such that $|mD|$ gives a birational map for every big
integral Weil divisor $D$ on a projective klt threefold with $K\sim0$
\cite[Corollary~1.4]{BirkarPol}; its moving part is big. Where a
rational divisor ranges over a finite list in a fixed lattice, we
first clear a common denominator.

\subsection{Numerical changes under a flop}
An elementary contraction here contracts one extremal ray of the
closed cone of effective curves and has relative Picard number one. A
birational contraction is \emph{small} if it contracts no divisor.
The flop of a small contraction replaces it by the opposite small
model over the same target and identifies divisor lattices by strict
transform. A step is \emph{$D$-directed} when the current transform of
$D$ is negative on the contracted ray. Write $\eta$ for the generator
of the semigroup of integral covectors on this ray, with the effective
sign; it need not be represented by a curve. Write $D\eta=\eta(D)$.
Let $n_j$ count the isolated $(-1,-1)$-curves of class $j\eta$ in the
local deformations of the exceptional locus, summed over all its
connected components as in \cite[\S1]{Wilson}; here $(-1,-1)$
specifies the two summands of the normal bundle of a smooth rational
curve. Only finitely many $n_j$ are nonzero, and at least one is
positive for a nontrivial flop. On the flopped model the cubic and
Chern form become
\begin{equation}\label{eq:flop-laws}
 F'(D)=F(D)-\sum_j n_j\bigl(jD\eta\bigr)^3,\qquad
 c'(D)=c(D)+2\sum_j n_j jD\eta .
\end{equation}
We use the directed flop theorem and these transformation formulas as
in \cite[\S1, formula (1) and proof of Proposition~1.1]{Wilson}. A
rational divisor with a movable multiple has a smooth nef model
reached by finitely many directed elementary flops: run the threefold
minimal model program for a sufficiently small positive rational
multiple of a general member of a movable system. The pair is klt,
and curves covering a divisor or the whole space cannot have negative
degree against the moving system, so each step is small. Movability
is preserved by strict transform, flops preserve smoothness, and
termination holds in dimension three \cite{KMBook,KollarFlops}. On
the nef model the volume equals the cube. Nonnegativity of the Chern
degree on nef classes follows by continuity from the Ricci-flat
Chern--Weil formula; on an ample class the degree is strictly positive
for simply connected threefolds, since a flat compact manifold has
Euclidean universal cover.

For such a directed step put $k=-jD\eta>0$, repeated $n_j$ times. The
cube increases by $\sum k^3$ and the Chern degree decreases by
$2\sum k$; these degrees are integral when $D$ is integral. Summing
over the entire sequence and then using the approximation above gives,
for every $x\in\overline{\mathrm{Mov}}(X)$,
\begin{equation}\label{eq:volume-correction}
 c(x)\ge0,\qquad
 0\le\operatorname{vol}(x)-F(x)\le (c(x)/2)^3 .
\end{equation}
Indeed $\sum k^3\le(\sum k)^3$, and $2\sum k$ is at most the original
Chern degree.

On a very general simply connected representative, a rigid
non-movable prime $E$ has a directed model on which its transform $T$
is exceptional for a primitive divisorial contraction, mapping to a
point (type II) or to a smooth rational curve (type
$\mathrm{III}_0$). On this model $T^3\le9$ in type II, $T^3\le8$ in
type $\mathrm{III}_0$, and $2T^3+c'(T)=12$
\cite[\S2, equations (2), (3) and Proposition~2.2]{Wilson}. Writing
$a=T^3$ and using the positive degrees just defined yields
\begin{equation}\label{eq:rigid-weights}
 E^3=a-\sum k^3,\qquad c(E)=12-2a+2\sum k .
\end{equation}
In particular $c(E)\ge-6$ and $2E^3+c(E)\le12$ for a rigid prime. If
$c(E)<0$, then $a\in\{7,8,9\}$ and $\sum k\le a-7$. The only way to
achieve $\sum k=2$ is with $a=9$, and the multiset of weights is then
$\{1,1\}$ or $\{2\}$; all other cases have $\sum k=0$ or $1$. Together
with \eqref{eq:volume-correction} this gives, for all primes of
negative Chern degree, the list of possible pairs
\begin{equation}\label{eq:negative-chern-pairs}
        (E^3,c(E))\in\{(9,-6),(8,-4),(7,-2),(1,-2)\}.
\end{equation}
We shall use the terminal geometry in the last step of the rank-three
analysis.

\begin{lemma}\label{lem:zero-correction-nef}
Let $x$ lie in the closed movable cone of a smooth projective strict
Calabi--Yau threefold. If $\operatorname{vol}(x)=x^3$, then $x$ is nef.
\end{lemma}
\begin{proof}
If $x$ is negative on a curve $C$, choose a rational big movable class
$B$ with $B-x$ ample and $BC<0$; such classes can be taken
arbitrarily close to $x$ by adding a small ample class and perturbing
rationally in the resulting open set. The cone theorem, applied to a
klt effective boundary representing a small positive multiple of $B$,
gives a $B$-negative extremal ray. A moving multiple has nonnegative
degree on any family of curves sweeping a divisor or the threefold,
so this contraction is small. If $\eta$ is the primitive class on
this ray, then $x\eta<B\eta<0$. Fix this ray and choose rational big
movable classes $B_i\to x$ with $B_i\eta<0$. Start a $B_i$-directed
program with this same contraction and flop. The first increase in the
cube is at least $|B_i\eta|^3$ by \eqref{eq:flop-laws}, and the
subsequent increases are nonnegative. On the nef model the cube equals
$\operatorname{vol}(B_i)$. Passing to the limit gives
$\operatorname{vol}(x)-x^3\ge |x\eta|^3>0$.
\end{proof}

\subsection{Restriction to surfaces and moving linear systems}

\begin{lemma}\label{lem:lorentz-big}
Let $X$ be a smooth projective threefold with trivial canonical
bundle, $h$ a very ample divisor and $D$ a rational divisor class.
Suppose $D^3,D^2h,Dh^2>0$, and $DhE>0$ for every prime divisor $E$.
Then $D$ is big.
\end{lemma}
\begin{proof}
If $D$ is not big, let $t_0\ge0$ be the least parameter for which
$D+t_0h$ is pseudoeffective. The ray meets the boundary of the
pseudoeffective cone at $L_0=D+t_0h$. Write its divisorial Zariski
decomposition as $L_0=P+\sum b_jE_j$, with $P$ in the closed movable
cone and the sum effective \cite{Boucksom}. On a very general smooth
$S\in|h|$ the restriction $P|_S$ is nef: approximate $P$ by rational
classes admitting movable multiples and choose $S$ containing none of
the base curves in this countable collection. Bertini makes every
$E_j|_S$ integral. A curve on $S$ distinct from these curves has
nonnegative intersection with $P|_S$ and with every $E_j|_S$. For the
curve $E_j|_S$ its degree against $L_0$ is
$DhE_j+t_0h^2E_j>0$. Thus $L_0|_S$ is nef.

For rational $t>t_0$ set $T=D+th$; the restriction $T|_S$ is ample.
If $n>0$, $nT$ is integral and $j\ge1$, then adjunction $K_S=h|_S$
and Kodaira vanishing give $H^1(S,(nT+jh)|_S)=0$, since
$(nT+(j-1)h)|_S$ is ample. Hence
$H^2(X,nT+(j-1)h)\to H^2(X,nT+jh)$ is injective for every $j$, and
Serre vanishing for large $j$ gives $H^2(X,nT)=0$. Also
$H^3(X,nT)=0$ since $Th^2>0$. Riemann--Roch yields
$\operatorname{vol}(T)\ge T^3$, and continuity at $t_0$ gives
$\operatorname{vol}(L_0)\ge L_0^3>0$, contradicting the boundary
condition.
\end{proof}

\begin{lemma}\label{lem:square-zero-nef-test}
Let $R$ be a rational divisor class on a smooth projective
Calabi--Yau threefold and $h$ a very ample divisor. Suppose $R^2=0$
as a numerical curve class and $Rh^2>0$. Then $R$ is nef if and only
if $RhE\ge0$ for every prime divisor $E$.
\end{lemma}

\begin{proof}
Necessity follows by intersecting the prime with a general member of
$|h|$. Conversely $R+th$ satisfies Lemma~\ref{lem:lorentz-big} for
every rational $t>0$, so $R$ is pseudoeffective. The functional
$B\mapsto RhB$ is nonnegative on the pseudoeffective cone, vanishes
at $R$ and is positive at $h$; thus $R$ lies on its boundary and
$\operatorname{vol}(R)=0$.

Take the divisorial Zariski decomposition $R=P+N$. Since $P$ is
pseudoeffective and $N$ effective, $RhP=0$ and $RhE=0$ for each prime
component $E$ of $N$. A class in the closed movable cone satisfies
$hP^2\ge0$, by intersecting movable divisors and passing to the limit.
On the other hand $hP^2=hN^2\le0$ by the Hodge index theorem on
$R^{\perp_{q_h}}$, so equality holds and $N$ is proportional to $R$.
If $N\ne0$, the proportionality factor is positive by pairing with
$h^2$. For each prime component $E$ of $N$ we have $RhE=R^2E=0$; on a
resolution of $E$ the pullback of $h$ has positive square, so the
pullback of $R|_E$ is numerically trivial by the surface Hodge index
theorem. Hence $R$ is nonnegative on all curves in the support of $N$,
and on all other curves by effectivity of $N$.

If $N=0$, apply Lemma~\ref{lem:zero-correction-nef} to the class $R$ in
the closed movable cone, since $\operatorname{vol}(R)=R^3=0$.
\end{proof}

\begin{lemma}\label{lem:mixed-mobile-bound}
Let $A$ be a big integral divisor on a smooth strict Calabi--Yau
threefold, and assume that $|A|$ is movable and defines a birational
map. If $w$ is nef with $w^2A>0$, then
\[
  v=\operatorname{vol}(A)\le\frac{(wA^2)^2}{w^2A},
  \qquad 0\le c(A)\le10v+36+2(v-A^3).
\]
\end{lemma}
\begin{proof}
Take $A$-directed flops to a smooth model $X'$ on which the transform
$A'$ is nef; then $v=(A')^3$. Choose an ample $h$, and on a common
smooth resolution let $H$ be the pullback of $w+\epsilon h$, $N$ the
pullback of $A'$, and $J$ the difference of $N$ and the pullback of
$A$. The divisor $J$ is exceptional over $X$, and the projection
formula gives $H^2J=H(p^*A)J=0$, where $p$ is the morphism to $X$.
Since $H^3>0$, the Hodge index theorem gives $HJ^2\le0$ by applying
the inequality $(H_\delta^2 J)^2\ge H_\delta^3(H_\delta J^2)$ to
ample $H_\delta\to H$. Thus $H^2N=(w+\epsilon h)^2A$ and
$HN^2\le(w+\epsilon h)A^2$. Khovanskii--Teissier for the nef classes
$H,N$ gives $(HN^2)^2\ge(H^2N)N^3$; since $H^2N\to w^2A>0$, passing to
the limit proves the first inequality.

The image of $|A'|$ in $\mathbb P^{h^0(A')-1}$ is nondegenerate and
has degree at least $h^0(A')-3$. On resolving the system its free part
has cube equal to this degree, which is at most $v$ by monotonicity of
volume. Vanishing and Riemann--Roch give
$0\le c_2(X')A'=12h^0(A')-2v\le10v+36$. Each positive integral flop
degree $k$ contributes $k^3$ to the increase in the cube and $2k$ to
the decrease in the Chern degree, with the same multiplicities
\cite[\S1]{Wilson}. Summing gives $0\le c(A)-c_2(X')A'\le 2(v-A^3)$.
\end{proof}

\section{Definite restriction to the hyperplane}\label{sec:definite}

\begin{theorem}\label{thm:definite}
Suppose $\operatorname{rk} L\ge3$ and the fixed integral cup cubic
admits a rational factorization $F=\ell q$ with $q|_{\ker\ell}$
definite. Then the simply connected strict threefolds realizing this
integral cubic meet only finitely many deformation components, even
when the Chern functional varies.
\end{theorem}

\begin{proof}
Choose the signs of the factors so that the restriction of $q$ to
$V=\ker\ell$ is negative definite; its orthogonal axis is rational.
Take a primitive lattice generator $z$ of that axis with $\ell(z)>0$,
write a class as $sz+v$ with $v\in V$, and absorb the positive
constant $\ell(z)$ into the quadratic factor. Thus
\[
               F(s,v)=s(bs^2-\|v\|^2),\qquad b=z^3,
\]
for a fixed positive definite rational form on $V$. For a prime
$E=(e,U)$ the restriction of $3q_E$ to $V$ is $-e\langle\ ,\ \rangle$,
and since $\dim V\ge2$ the surface index theorem implies $e\ge0$. The
same argument, together with positivity of the ample cube, gives
$s(h)>0$ for every ample $h$. Normalize a rational ample class to
$h=(1,H)$; then $b>\|H\|^2$ and
\[
       zhE=\tfrac12 h^2E+\tfrac e6(3b+\|H\|^2)>0 .
\]
Also $z^3=z^2h=b>0$ and $zh^2=b-\|H\|^2/3>0$. Lemma~\ref{lem:lorentz-big},
applied using a very ample multiple of $h$, shows that $z$ is big on
every threefold under consideration.

By \cite[Corollary~1.4]{BirkarPol}, $|mz|$ defines a birational map
for a fixed positive integer $m$. Let $P=(u,p)$ be its moving part.
The functional $s$ is nonnegative on effective divisors and nonzero,
so $0<u\le m$ by bigness of $P$. Two general members of $|P|$
intersect properly, whence
\[
  0\le 3hP^2=3bu^2-\|p\|^2-2u\langle H,p\rangle.
\]
Cauchy--Schwarz gives $\|p\|\le3\sqrt b\,u$ and
$-8bu^3\le P^3\le bu^3$. Two polarizations of the cubic give
\begin{align*}
 3(2u h^2P-hP^2)&=3u^2(b-\|H\|^2)+\|p-uH\|^2,\\
 3hP^2&=3bu^2+u^2\|H\|^2-\|p+uH\|^2 .
\end{align*}
In particular $hP^2\le2u h^2P$ and $hP^2\le4bu^2/3$.

Apply Lemma~\ref{lem:mixed-mobile-bound} with $w=h$. The preceding
two inequalities yield
\[
    0<\operatorname{vol}(P)
       \le\frac{(hP^2)^2}{h^2P}\le\tfrac83 b m^3 .
\]
Together with $P^3\ge-8bm^3$, the Chern estimate of that lemma bounds
$c_2(X)P$. Thus both $P^3$ and $c_2(X)P$ range over finite sets
depending only on $b$ and $m$, and Wilson's boundedness criterion
\cite[Proposition~1.1]{Wilson} proves the assertion.
\end{proof}

\section{Tangency along the hyperplane}\label{sec:tangent-full}

Let $W$ be a rational vector space of dimension at least one, with
positive definite rational inner product $\langle\ ,\ \rangle$. Fix a
full lattice $L$ in $\mathbb Q^2\oplus W$ and extend the coordinates
and the inner product to the real vector space. Consider
\[
 F(s,t,v)=s^2t-s\|v\|^2,\qquad \|v\|^2=\langle v,v\rangle .
\]
The radical of the quadratic factor restricted to $s=0$ is generated
by the rational vector $z=(0,1,0)$. The coordinates $s,t$ take values
in fixed discrete subgroups of $\mathbb Q$ on $L$. Throughout the
paper, \emph{vertical} relative to a specified linear factor $s$
means $s(E)=0$; this requires no morphism to a base.

\begin{theorem}\label{thm:tangent-full}
For fixed integral divisor lattice, cup cubic of the displayed form
and second Chern functional, the simply connected strict threefolds
realizing these data meet finitely many deformation components.
\end{theorem}

\begin{proof}
For any prime $E=(e,t_E,v_E)$ the restriction of $3q_E$ to $W$ is
$-e\langle\ ,\ \rangle$. If $e<0$, split off this positive block: the
remaining symmetric two-by-two block in $s,t$ has off-diagonal entry
$e$ and vanishing lower diagonal entry, hence also has a positive
direction. This contradicts the surface index theorem. Thus $e\ge0$.
The same argument for an ample class, together with positivity of its
cube, makes its first coordinate positive. Normalize a rational ample
direction to $h=(1,T,H)$, with $T>\|H\|^2$. Since $z^2=0$, $3zh^2=1$
and $3zhE=e\ge0$ for each prime, Lemma~\ref{lem:square-zero-nef-test}
gives nefness of $z$, whose numerical dimension is one. If $c(z)>0$,
an integral multiple of $z$ is semiample by Oguiso's criterion
\cite[Proposition~2.5]{DF}, and the resulting fibration places these
components in the bounded collection of \cite[Corollary~1.2]{EFGMS}.

Nef Chern nonnegativity leaves the case $c(z)=0$. Work on a very
general representative and write $c(s,t,v)=\kappa s+\langle V,v\rangle$
with $V\in W_{\mathbb Q}$. Wilson's estimates give $c(E)\ge-6$ on
every prime and $c(E)\ge0$ when $E^3=0$
\cite[Remark~1.2 and proof of Proposition~2.2]{Wilson}; in particular
$c(E)\ge0$ for $e=0$. The positive values of the rational coordinate
$s$ on the lattice are bounded away from zero, so $c+Ks$ is
nonnegative on the pseudoeffective cone for some $K$. If $V\ne0$,
choose $u\in\mathbb Q_{>0}$ so large that
$\kappa+K+\langle V,H\rangle-u\|V\|^2<0$, and put $D=(1,R,H-uV)$ with
$R$ rational. Polarization gives
\[
 3DhE=3h^2E+e(R-T+u\langle V,H\rangle)+u\langle V,v_E\rangle .
\]
Since $\langle V,v_E\rangle\ge-(K+\kappa)e$, the strict mixed
intersection test holds for every prime once
$R>T+u(K+\kappa-\langle V,H\rangle)$; the scalar tests
$D^3,D^2h,Dh^2>0$ hold after further increasing $R$.
Lemma~\ref{lem:lorentz-big} makes $D$ big, although
$(c+Ks)(D)<0$ by our choice of $u$. Hence $c=\kappa s$, with
$\kappa>0$ since the Ricci-flat Chern--Weil formula gives $c(h)>0$ on
a simply connected Calabi--Yau threefold.

\smallskip
\noindent\emph{A lower bound for the quadratic term.}
There is a constant $C$ depending only on the fixed numerical data
such that all primes $E$ with $e>0$ satisfy
\begin{equation}\label{eq:parabolic-lower}
             t_E/e\ \ge\ \|v_E/e\|^2-C.
\end{equation}
The same estimate holds for an integral big movable divisor: in the
movable case \eqref{eq:volume-correction} gives
$F(E)\ge-(\kappa e/2)^3$. For a rigid non-movable prime, the terminal
cube $a$ and the positive integral weights of \eqref{eq:rigid-weights}
satisfy
\[
 a\ge(12-\kappa e)/2,\qquad
 \sum k=(\kappa e+2a-12)/2\le(\kappa e+6)/2 .
\]
Since $\sum k^3\le(\sum k)^3$, we obtain
\[
     F(E)\ge(12-\kappa e)/2-((\kappa e+6)/2)^3 .
\]
Now $F(E)/e^3=t_E/e-\|v_E/e\|^2$, and the positive values of $e$ are
bounded away from zero. This proves \eqref{eq:parabolic-lower}.

\smallskip
\noindent\emph{Primes in the tangent hyperplane.}
We show that for vertical primes $E=(0,t_E,v_E)$ the nonzero vectors
$v_E$ belong to a fixed finite set. Assume $v_E\ne0$; then
$3hE^2=-\|v_E\|^2<0$, so $E$ has no movable multiple. Since
$E^3=c(E)=0$, \eqref{eq:rigid-weights} gives $\sum(k^3-k)=6$ and
$\sum k^3\le9$, so there is exactly one weight two and at most one
weight one; in particular a first flop exists. Its primitive integral
covector $\alpha$ satisfies $1\le|\alpha(E)|\le2$. After this flop the
polar of $E$ becomes $q_E+\delta\alpha^2$ for some $\delta>0$, where
$\alpha^2(x,y)=\alpha(x)\alpha(y)$, and it still has positive index
at most one. The form $q_E$ has rank two and signature $(1,1)$ on the
quotient by its radical
\[
           \{(0,t,w):\langle v_E,w\rangle=0\}.
\]
Consequently $\alpha$ kills the radical: otherwise one could add a
radical vector to a $q_E$-positive vector so as to kill its
$\alpha$-value, and together with a radical vector of nonzero
$\alpha$-value this would produce a positive plane for the new polar.

Let $\Lambda$ be the image of $L\cap\{s=0\}$ in $W$; it is a full
lattice. Since $\alpha$ vanishes on $z$, it induces an integral
functional on $\Lambda$, proportional to $\langle v_E,-\rangle$ and
nonzero since $\alpha(E)\ne0$. In a basis of $\Lambda$ let $G$ be a
positive integral multiple of the Gram matrix, and write $v_E=n v_0$
with $n>0$ and $v_0$ primitive in $\Lambda$. The greatest common
divisor $g$ of the coordinates of $Gv_0$ divides $|\det G|$ by the
adjugate identity, and the induced functional is a nonzero integral
multiple of $Gv_0/g$. Thus
\[
       2\ge |\alpha(E)|\ge n\,v_0^{\mathsf T}Gv_0/|\det G|.
\]
Positive definiteness proves the claimed finiteness.

\smallskip
\noindent\emph{Choosing a big divisor from a finite list.}
For $\lambda\in W_{\mathbb R}$ consider the map $T_\lambda$ given by
\[
 (s,t,v)\longmapsto
     (s,t+2\langle\lambda,v\rangle+s\|\lambda\|^2,v+s\lambda).
\]
These maps preserve $F$ and $c$ and satisfy
$T_\lambda T_\mu=T_{\lambda+\mu}$. In a rational basis of $W$ and an
integral basis of $L$, all entries of $T_\lambda-I$ are rational
polynomials of degree at most two with zero constant term. If $d$
clears their denominators, parameters in $d\mathbb Z^{\dim W}$ give
integral matrices with integral inverse $T_{-\lambda}$. As $T_\lambda$
sends $H$ to $H+\lambda$ on $s=1$, we may take $H$ in a fixed bounded
parallelepiped by changing the marking. For all primes with $e=0$,
$h^2E>0$ gives $t_E>2\langle H,v_E\rangle$. Enlarge the parallelepiped
to a bounded open box. On this box a finite list of rational centres
$w$ suffices to satisfy $t_E>2\langle w,v_E\rangle$ simultaneously
for the vertical primes on each representative: indeed $v_E$ belongs
to the finite list just proved and $t_E$ lies in a discrete subgroup
with a uniform lower bound, so only finitely many nonconstant
inequalities can meet the box. Any simultaneous system that occurs
cuts out a nonempty open subset containing $H$, from which we choose a
rational point.

For the chosen $w$, take $D=(1,R,w)$ with $R$ a large fixed rational
number. For $e>0$ put $p=v_E/e$; then
\[
 3DhE/e=R+T+t_E/e-\langle H+w,p\rangle-\langle H,w\rangle>0
\]
uniformly for $R$ sufficiently large, since by
\eqref{eq:parabolic-lower} the right-hand side is at least
\[
 R+T-C-\tfrac14\|H+w\|^2-\langle H,w\rangle .
\]
For $e=0$ the mixed test follows by averaging the strict inequalities
for $w$ and $H$. The scalar tests are
\begin{align*}
 D^3&=R-\|w\|^2,\\
 3D^2h&=T+2R-\|w\|^2-2\langle H,w\rangle,\\
 3Dh^2&=R+2T-\|H\|^2-2\langle H,w\rangle .
\end{align*}
They are positive for one $R$, since $T>\|H\|^2$ and $w,H$ are
bounded. Lemma~\ref{lem:lorentz-big} gives bigness of $D$.

Take $C'\ge C+\max_w\|w\|^2$. The functional
$\lambda_w(s,t,v)=t-2\langle w,v\rangle+C's$ is nonnegative on all
primes, by \eqref{eq:parabolic-lower} and completion of the square
when $e>0$, and by the choice of $w$ when $e=0$. A common denominator
and \cite[Corollary~1.4]{BirkarPol} give a fixed $m$ for which $mD$ is
integral and $|mD|$ is birational. Its integral moving part
$P=(e,t,v)$ satisfies $0<e\le m$ and
$\lambda_w(P)\le m\lambda_w(D)$. The movable version of
\eqref{eq:parabolic-lower} gives
\[
 \lambda_w(P)\ge \|v-ew\|^2/e+
                           (C'-C-\|w\|^2)e .
\]
Since $e\le m$ and $C'\ge C+\|w\|^2$, this yields
$\|v-ew\|^2\le m^2\lambda_w(D)$. The finite list of $w$ thus bounds
$v$ uniformly; the upper bound on $\lambda_w(P)$ and the lower bound
for $t$ then bound $t$ as well. Only finitely many integral $P$
occur, so \cite[Proposition~1.1]{Wilson} gives finiteness of the
components.
\end{proof}

\section{A Lorentzian quadratic factor}\label{sec:split-lorentz}

Let $s\in L^\vee$ be a primitive linear factor, so that
$s(L)=\mathbb Z$ and $F=sQ_0$ over $\mathbb Q$. Suppose $Q_0$
restricts to a nondegenerate form of signature $(1,r-2)$ on $V=\ker s$.
There is a unique rational $z$ with $s(z)=1$ and $B_{Q_0}(z,V)=0$.
Write $x=s(x)z+v$ and put $Q=Q_0|_V$, $B=B_Q$ and $b=Q_0(z)$. Thus
\[
 x=(s(x),v),\qquad F(x)=s(x)Q(v)+b\,s(x)^3 .
\]
We allow $b=0$. Take a very general simply connected representative and
a very ample divisor $h=(a,H)$. For any class $x=(e,U)$ the matrix of
$3q_x$ is
\[
  \begin{pmatrix}3be&B(U,-)\\ B(U,-)^{\mathsf t}&eB\end{pmatrix}.
\]
If $r\ge4$, the surface index bound applied to a prime $E=(e,U)$ forces
$e\ge0$, since $B$ has at least two negative eigenvalues. In rank three
we shall use the same argument under the explicit assumption that $s$
is nonnegative on all prime divisors of the chosen very general
representative. In either case $a>0$, since $s$ is nonnegative on
effective divisors and $F(h)>0$ excludes $a=0$. The Schur complement
for $q_h$, of signature $(1,r-1)$, gives $Q(H)>3ba^2$, while the
positive cube gives $Q(H)>-ba^2$; in particular $H$ is timelike. A
vector $w$ is called \emph{future timelike} if $Q(w)>0$ and
$B(H,w)>0$. These inequalities define the component of $\{Q>0\}$
containing $H$, independent of the ample class by connectedness. A
nonzero vector in its closure is future causal, and a vector of
negative square is spacelike. We identify $w\in V$ with $(0,w)$.

\begin{proposition}\label{thm:hyperplane-fibration}
Under these hypotheses, if $c|_V\ne0$, the very general
representative admits a fibration over a positive-dimensional base of
dimension at most two.
\end{proposition}
\begin{proof}
There is a constant $K\ge0$ for which $c+Ks$ is nonnegative on the
pseudoeffective cone. Indeed $c$ is nonnegative on movable classes,
and on a very general member every prime without a movable multiple is
rigid non-movable. A prime $E$ with $c(E)<0$ satisfies $c(E)\ge-6$ and
$E^3>0$ by \cite[Proposition~2.2 and its proof]{Wilson}, so $s(E)$ is
a positive integer.

The projection $D=(0,H)$ of $h$ satisfies
\[
 D^3=0,\qquad D^2h=aQ(H)/3,\qquad Dh^2=2aQ(H)/3
\]
and
\[
 DhE=\tfrac12h^2E+\tfrac e6\bigl(Q(H)-3ba^2\bigr)>0
\]
for every prime $E=(e,U)$. For rational $t>0$ the restriction criterion
of Lemma~\ref{lem:lorentz-big} gives bigness of $D+th$, so $D$ is
pseudoeffective and $c(D)=(c+Ks)(D)\ge0$. The projections of rational
ample classes span $V$; after changing $h$ and taking a very ample
multiple we may arrange $c(D)>0$.

Write $D=P+N$ for its divisorial Zariski decomposition. Approximating
$P$ by rational classes with movable multiples gives $P|_S$ nef on a
very general smooth $S\in|h|$, chosen to contain none of the base
curves of the approximating systems. Each prime summand of $N$ cuts
out an integral curve by Bertini, of positive $D$-degree by the
displayed formula, and on all other curves of $S$ the restriction of
$N$ is nonnegative. Hence $D|_S$ is nef and has positive square. For
positive divisible $n$ and $j\ge1$, adjunction and
Kawamata--Viehweg vanishing give $H^1(S,(nD+jh)|_S)=0$, and the
restriction sequences together with Serre vanishing imply
$H^2(X,nD)=0$. Also $H^3(X,nD)=0$ since $Dh^2>0$, so
$h^0(X,nD)\ge n c(D)/12$ by threefold Riemann--Roch. For sufficiently
large divisible $n$ the moving part $T$ of $|nD|$ has at least two
sections. Nonnegativity of $s$ on both summands of $nD$ gives
$s(T)=0$, so $T^3=0$ and $T$ lies on the boundary of the
pseudoeffective cone; in particular its volume is zero, and
Lemma~\ref{lem:zero-correction-nef} gives nefness. For a general
$T_0\in|T|$ the pair $(X,\epsilon T_0)$ is klt for small positive
rational $\epsilon$, so three-dimensional log abundance
\cite{LogAbundance} gives semiampleness of $T$. Its sections and its
vanishing cube give the asserted dimensions after Stein factorization.
\end{proof}

\begin{lemma}\label{lem:rigid-hessian-rank}
For a rigid non-movable prime $E$ on a very general representative,
$\operatorname{rank}q_E+E^3\le10$.
\end{lemma}
\begin{proof}
An $E$-directed sequence of primitive flops ends at an exceptional
prime $T$ of a primitive divisorial contraction \cite[\S2]{Wilson}. At
each flop the polar changes by a matrix of rank at most one, and the
cube of $E$ increases by a positive integer. At a contraction to a
point, pullbacks from the target restrict trivially on $T$, so
$\operatorname{rank}q_T\le1$ and $T^3\le9$. At a contraction to a curve
these restrictions span at most a line, and since the pullbacks have
codimension one, $\operatorname{rank}q_T\le2$ and $T^3\le8$. Both
terminal degree bounds follow from \cite[\S2]{Wilson}, and the stated
inequality follows along the sequence.
\end{proof}

\subsection{The Chern form on the linear factor}\label{sec:lorentz-chern-axis}
In the next two lemmas suppose $c=\kappa s$. Then $\kappa>0$ by the
Ricci-flat Chern--Weil formula, since vanishing on an ample class
would make the compact simply connected threefold flat. A vertical
prime has the form $(0,U)$. Write $\Lambda=L\cap V$.

\begin{lemma}\label{lem:nef-projection}
Let $w\in V$ be rational and future timelike. If $B(w,U)>0$ for all
vertical primes $(0,U)$ with $Q(U)<0$, then $w$ is nef and $whE>0$ for
every prime $E$.
\end{lemma}
\begin{proof}
For a vertical prime, $h^2E>0$ gives $B(H,U)>0$; when $Q(U)\ge0$ this
puts $U$ in the closed future cone. Thus $whE=aB(w,U)/3>0$ for all
vertical primes. For $e>0$ the form $q_E$ restricts to $eB/3$ on $V$.
On a resolution of $E$ the restriction of $h$ has positive square, and
$hE(0,H)>0$ by the mixed identity in
Proposition~\ref{thm:hyperplane-fibration}. Every future timelike $w$
satisfies $w^2E=eQ(w)/3>0$, so the pairing $whE$ cannot vanish by the
surface Hodge index theorem and has the same sign on the entire
component. We have $w^2h=aQ(w)/3>0$ and $wh^2=2aB(w,H)/3>0$.

For rational $t>0$ the divisor $w+th$ is big by
Lemma~\ref{lem:lorentz-big}; on a very general member of $|h|$ its
restriction is nef and big by the divisorial decomposition and the
curve test in Proposition~\ref{thm:hyperplane-fibration}. The
restriction sequences there, now with $w+th$ in place of $D$, give
$\operatorname{vol}(w+th)\ge F(w+th)$.

Write $w+th=P_t+N_t$ for the divisorial Zariski decomposition. Both
summands are pseudoeffective, so their $h^2$-degrees, and hence their
norms, are bounded as $t\downarrow0$ on this fixed threefold. Pass to
a sequence of positive rational $t$ tending to zero for which
$P_t\to P$ and $N_t\to N$. Then $w=P+N$, with $P$ in the closed
movable cone and $N$ pseudoeffective. Write $P_t=(u_t,W_t)$;
nonnegativity of $s$ gives $0\le u_t\le ta$ and $P,N\in V$. The
equality of the volumes of $P_t$ and $w+th$, together with
\eqref{eq:volume-correction} and $c(P_t)=\kappa u_t$, gives
\[
 ta Q(w+tH)+b(ta)^3
 \ \le\ \operatorname{vol}(P_t)
 \ \le\ u_t Q(W_t)+bu_t^3+(\kappa u_t/2)^3 .
\]
Divide by $ta$ and pass to the upper limit; this yields
$0<Q(w)\le\max\{Q(P),0\}$, hence $Q(P)\ge Q(w)$.

As $F(P)=c(P)=0$, \eqref{eq:volume-correction} and
Lemma~\ref{lem:zero-correction-nef} make $P$ nef. We have $whN\ge0$
by the prime inequalities and closure, and $PhN\ge0$ by nefness. Since
$3hxy=aB(x,y)$ for $x,y\in V$, these give
\[
Q(w)\ge B(w,P)\ge Q(P)\ge Q(w).
\]
Equality gives $B(w,N)=Q(N)=0$. The orthogonal complement of the
timelike vector $w$ is negative definite, so $N=0$ and $w=P$.
\end{proof}

\begin{lemma}\label{lem:vertical-reflection}
There is a number $q_0>0$ depending only on the marked integral cubic
such that each representative under consideration has an integral nef
future timelike $w\in\Lambda$ with $Q(w)=q_0$ and $B(w,U)>0$ for every
vertical prime $(0,U)$.
\end{lemma}
\begin{proof}
A vertical prime $E=(0,U)$ with $Q(U)<0$ satisfies $hE^2<0$ and has no
movable multiple. Take its directed flops to an exceptional divisor $T$
on a smooth model. The terminal identity $2T^3+c_2T=12$ of
\cite[\S2]{Wilson} gives $\sum(k^3-k)=6$, since $E^3=c(E)=0$; here the
positive integral flop degrees $k$ are counted with multiplicities.
Thus a first flop exists, and its primitive integral curve functional
$\eta$ satisfies $0<|\eta(E)|\le2$. On the original divisor space the
transformed surface polar is $q_E+u\eta^2$ for $u>0$. Both surface
polars have positive index at most one, and $q_E$ has a positive
direction. Hence $\eta$ kills its radical, since otherwise the
correction would give a positive plane spanned by a positive vector
and a radical vector. The intersection of $V$ with the radical of the
full polar is $U^\perp$, so
\[
    \eta(x)/\eta(E)=B(x,U)/Q(U)\qquad(x\in V).
\]
Hence $R_U(x)=x-2B(x,U)U/Q(U)=x-(2/\eta(E))\eta(x)U$ preserves
$\Lambda$, because $2/\eta(E)$ is integral. This involution preserves
the future cone, since it fixes a timelike vector.

These hyperplanes form a locally finite collection inside the timelike
cone, uniformly over the chosen representatives. To see this, multiply
$B$ by a fixed integer to obtain an integral Gram matrix of determinant
$\Delta\ne0$, and write $U=m u$ with $u$ primitive. The bound on
$\eta(E)$ gives $m\le2$. Integrality of the reflection gives
$|B(u,u)|\mid 2\gcd B(u,\Lambda)$ for the rescaled pairing, and the
gcd divides $|\Delta|$ by the adjugate identity. Undoing the fixed
rescaling gives $-C\le Q(U)<0$ for a constant $C$ independent of the
representative. Use the arrangement of \emph{all} hyperplanes
$u^\perp$ with $u\in\Lambda$ and $-C\le Q(u)<0$. It is invariant under
lattice isometries and locally finite in the timelike cone: indeed
$-B$ is uniformly positive definite on the orthogonal complements of a
compact set of unit timelike vectors, which bounds the Euclidean norm
of every such $u$ whose hyperplane meets that set. Choose a rational
timelike vector outside all hyperplanes of lattice vectors with
negative norm of this bounded size, and scale it to a lattice vector
$w_0$. Set $q_0=Q(w_0)$, choosing the sign of $w_0$ to be future on
each representative.

Whenever $B(w_0,U)<0$ for a vertical prime, apply $R_U$ and repeat.
Each reflection strictly decreases $B(H,w_0)$, since $B(H,U)>0$. This
number belongs to a discrete subgroup, as $H$ is rational and all
reflected vectors are integral, and is bounded below by
$\sqrt{Q(H)q_0}$; thus the procedure terminates. Orthogonality is
excluded because the full bounded-norm hyperplane collection is
invariant under the lattice isometries. All other vertical classes are
nonzero future causal, and Lemma~\ref{lem:nef-projection} finishes the
proof.
\end{proof}

\begin{theorem}\label{thm:lorentz-chern-axis}
Fix the integral cubic $F=sQ+bs^3$ of the indicated signature. Its
simply connected strict threefolds have only finitely many unmarked
deformation components in rank $r\ge4$, allowing the Chern functional
to vary. In rank three the same conclusion holds for components
admitting a very general representative on which $s$ is nonnegative
on every prime.
\end{theorem}
\begin{proof}
When $c|_V\ne0$, Proposition~\ref{thm:hyperplane-fibration} and the
boundedness of fibred threefolds \cite[Corollary~1.2]{EFGMS} suffice.
Suppose $c=\kappa s$ and choose $w$ as in
Lemma~\ref{lem:vertical-reflection}. Put $\theta(e,U)=B(w,U)$. For
every prime $E=(e,U)$ with $e>0$ we have
\[
                        \theta(E)\ge -q_0/2-3/e.
\]
Indeed, if $E$ has a movable multiple then $wE^2\ge0$. Otherwise take
a resolution $S$ of its normalization; the restriction $J$ of $w$ is an
integral nef and big divisor with $J^2=e q_0/3$. We verify
$\chi(\mathcal O_S)\le1$ without any normality assumption on $E$.
Since $h^0(X,E)=1$ and $H^1(X,\mathcal O_X)=0$, adjunction in
\[
0\to\mathcal O_X\to\mathcal O_X(E)\to\omega_E\to0
\]
gives $H^0(E,\omega_E)=0$. For the resolution $\pi:S\to E$ the trace
$\pi_*\omega_S\to\omega_E$ is injective, since it is an isomorphism at
the generic point and its source is torsion free. Thus $p_g(S)=0$ and
$\chi(\mathcal O_S)=1-h^1(S,\mathcal O_S)\le1$.

For the normalization $\nu:E^\nu\to E$, the conductor formula gives
$K_{E^\nu}+\mathfrak C=\nu^*K_E$ in codimension one, with
$\mathfrak C\ge0$: indeed finite duality identifies the canonical
module of the normalization with the conductor tensored by the
invertible $\omega_E$. On $S$ the strict transform of $\mathfrak C$
has nonnegative $J$-degree and every exceptional curve has degree
zero. Consequently $JK_S\le J\pi^*K_E=wE^2$ by adjunction. Vanishing
and surface Riemann--Roch for $K_S+J$ give
$J^2+JK_S\ge-2\chi(\mathcal O_S)\ge-2$; substituting
$wE^2=2e\theta(E)/3$ proves the claim. Consequently $\theta+Ks$ is
nonnegative on the pseudoeffective cone for $K=q_0/2+3$, using
$e\in\mathbb Z_{\ge1}$ off the vertical primes.

Put $z=(1,0)$ and choose a fixed positive integer $j$ with $j q_0>K$
and $b+j^2q_0>0$. We claim $G=z+jw$ is big. For each representative the
functional $3Gw(-)=\theta+jq_0s$ has a positive lower bound on unit
prime directions, and it is positive on every prime: a sequence of
unbounded integral primes whose unit directions approach a zero would
satisfy $e/\|E\|,\theta(E)/\|E\|\to0$ by the lower bound already
proved. For $e>0$ the surface index gives $Q(U)\ge3be^2$ by the Schur
complement; for $e=0$, any negative $Q(U)$ is uniformly bounded in
absolute value by the reflection argument. Every resulting unit limit
$(0,U_*)$ would therefore have $Q(U_*)\ge0$ and $B(w,U_*)=0$, which is
impossible in the orthogonal complement of a timelike vector. In
particular there is $\delta_X>0$ with $3GwE\ge\delta_X\|E\|$ for every
prime. Choose an integer $n>3\|Gh(-)\|_*/\delta_X$, using the dual
norm. Then $G(h+nw)E>0$ simultaneously for all primes; the choice of
$n$ need not be uniform. Also $G^3=b+j^2q_0>0$, $G^2w=2jq_0/3>0$ and
$Gw^2=q_0/3>0$; the last two inequalities are positivity of the
leading coefficients of $G^2(h+nw)$ and $G(h+nw)^2$, and increasing
$n$ if necessary makes both expressions positive. An integral multiple
of $h+nw$ is very ample, so Lemma~\ref{lem:lorentz-big} proves the
claim.

Clear the fixed denominator of $z$ and apply
\cite[Corollary~1.4]{BirkarPol}. For a fixed $m$ the moving part
$A=(u,U_A)$ of $|mG|$ is integral and defines a birational map.
Nonnegativity of $s$ and of $\theta+Ks$ on both parts shows $0<u\le m$
and uniformly bounds $|\theta(A)|$, since $s(G)=1$ and
$\theta(G)=j q_0$. By the index of the Lorentz form
$Q(U_A)\le\theta(A)^2/q_0$. A general member of $|A|$ is integral, so
also $Q(U_A)\ge3bu^2$ by its surface index; thus $A^3$ is bounded on
both sides in terms of $F$.

Finally $w^2A=u q_0/3>0$ and $wA^2=2u\theta(A)/3$. By
Lemma~\ref{lem:mixed-mobile-bound},
\[
  0<\operatorname{vol}(A)
     \le\frac{(wA^2)^2}{w^2A}
     =\frac{4u\theta(A)^2}{3q_0}.
\]
The right-hand side is bounded in terms of $F$, and the Chern estimate
of the same lemma together with the lower bound for $A^3$ bounds
$c(A)$. Both integers $A^3,c(A)$ thus belong to finite sets, and
Wilson's boundedness criterion \cite[Proposition~1.1]{Wilson}
concludes the proof.
\end{proof}

\section{Three linear factors in rank three}\label{sec:three-linear}

We use two restrictions on prime surfaces. The first detects a rational
covector even when the limiting ample class is irrational.

\begin{lemma}\label{lem:surface-null-ray}
Let $X_i$ be marked strict threefolds with fixed $(L,F,c)$ and let
$T_i$ be prime divisors of one integral class $T$. Suppose that ample
classes $h_i$ converge to $u$, with $Tu^2=0$ and $T^2u<0$. Then
$Tu(-)=\lambda\eta$ for a positive real number $\lambda$ and a
primitive covector $\eta\in L^\vee$ satisfying
$\eta(T)\in\{-1,-2\}$.
\end{lemma}
\begin{proof}
Suppose $0>TuB>T^2u/2$ for some $B\in L$. By compactness, a subsequence
of the multiples of $u$ converges modulo $L$. Taking differences of
pairs of indices with gaps tending to infinity gives $n_j\to+\infty$
and $A_j\in L$ with $A_j-n_ju\to0$. Set $D_j=A_j+B$. Riemann--Roch and
the restriction sequence give
\[
 \chi(T_i,\mathcal O_{T_i}(D_j))
 =\chi(\mathcal O_{T_i})+\tfrac12(TD_j^2-T^2D_j).
\]
The constant equals $T^3/6+c(T)/12$. Write $A_j=n_ju+\epsilon_j$, where
$\epsilon_j\to0$. Since $Tu^2=0$, dividing by $n_j$ gives the positive
limit $TuB-T^2u/2$. Moreover $TuD_j\to TuB<0$ and
$Tu(T-D_j)\to T^2u-TuB<0$. Fix $j$ large enough for the Euler
characteristic to be positive and both degrees negative. Replacing $u$
by $h_i$ preserves these strict inequalities for all sufficiently large
$i$. Thus neither $D_j$ nor $T-D_j$ has a section on $T_i$. Since $T_i$
is an integral Cartier surface with $\omega_{T_i}=\mathcal O_{T_i}(T)$,
duality gives $H^2(T_i,\mathcal O_{T_i}(D_j))=0$, contradicting the
positive Euler characteristic. The nonzero group $Tu(L)\subset\mathbb R$
therefore misses the interval $(T^2u/2,0)$, so equals $\lambda\mathbb Z$
for some $\lambda>0$. If $T^2u/\lambda\le-3$, the missing interval
would contain $-\lambda$. Dividing $Tu(-)$ by $\lambda$ gives the
assertion.
\end{proof}

\begin{lemma}\label{lem:three-curve-covector}
Let $E$ be a rigid non-movable prime on a very general simply connected
strict threefold. If $E^3=0$ and $q_E$ has rank two, then there is an
integral curve covector $\eta$ such that
\begin{equation}\label{eq:split-three-curve}
    \eta|_{\operatorname{rad}q_E}=0,\qquad 0<|\eta(E)|\le2 .
\end{equation}
\end{lemma}
\begin{proof}
If the $E$-directed program of \cite[\S2]{Wilson} starts with a flop,
let $\eta$ generate the primitive integral curve ray. The first cube
correction is at least $|\eta(E)|^3$ and the terminal exceptional cube
is at most nine; the polar on the transformed surface is $q_E+b\eta^2$
for $b>0$. If $\eta$ were nonzero on a radical vector $v$, we could
adjust a $q_E$-positive vector by a multiple of $v$ to put it in
$\ker\eta$, and together with $v$ this would give two positive
directions for the new polar, contradicting the surface index theorem.
If no flop is needed, $E$ is contracted. Contraction to a point gives
polar rank at most one, so the image is a curve. Let $f$ be the whole
cycle of a general conic fibre. As a Cartier fibre on $E$ it has
self-intersection zero and arithmetic genus zero, so adjunction on the
Gorenstein surface $E$ gives $Ef=K_Ef=-2$. For a radical vector $v$,
its restriction to a resolution of the normalization of $E$ is
square-zero and orthogonal to the positive-square pullback of an ample
class, so the surface index theorem makes this restriction numerically
zero. By the projection formula $v$ has degree zero on every curve in
$E$, since some curve on the resolution dominates it. Thus
$\eta=(-)\cdot f$ has the required properties.
\end{proof}

\begin{theorem}\label{thm:three-linear}
Fix $(L,F,c)$ with $\operatorname{rk}L=3$. If $F$ splits into linear
factors over $\mathbb C$, then the simply connected strict threefolds
realizing the data meet finitely many unmarked deformation components.
\end{theorem}
\begin{proof}
By Proposition~\ref{prop:intro-classes} the three projective factors
are independent and real, with a possibly nontrivial Galois action.
Write $F=kx_0x_1x_2$ in real factor coordinates with $k>0$, and choose
signs so that all coordinates of an ample class are positive. There
are finitely many sign choices.

On a very general representative, $q_E$ has positive index at most one
both for primes and for classes in the closed movable cone. In the
factor coordinates,
\[
 q_E=\frac{k}{6}
 \begin{pmatrix}
 0&E_2&E_1\\ E_2&0&E_0\\ E_1&E_0&0
 \end{pmatrix},
 \qquad \det q_E=\frac{k^3}{108} E_0E_1E_2 .
\]
A real symmetric matrix of size three with trace zero and negative
determinant has two positive eigenvalues. Thus $F\ge0$ on primes and on
the closed movable cone. Its convex interior contains the ample cone
and cannot meet a coordinate plane, since $F$ changes sign in every
neighbourhood of every point of such a plane. The movable cone is
therefore contained in the closed nonnegative octant, and every prime
$E$ outside this octant is rigid non-movable. By $F(E)\ge0$ and
$h^2E>0$, such a prime has one positive coordinate and two nonpositive
coordinates, at least one of them strictly negative. Wilson's
directed-flop formulas and the terminal identity
$2(E')^3+c'(E')=12$ give
\[
           0\le E^3\le9,\qquad -6\le c(E)\le12-2E^3 .
\]

For each index $j$ there is at most one prime outside the octant whose
positive coordinate has index $j$. Indeed, rescale the coordinates
positively so that $h=(1,1,1)$. If two such primes are $(a,-b,-d)$ and
$(a',-b',-d')$, ampleness gives $a>b+d>0$ and $a'>b'+d'>0$, and their
mixed product with $h$ is a positive multiple of
$-a(b'+d')-a'(b+d)+bd'+b'd<0$. Two distinct effective primes cannot
have negative mixed product with $h$.

We first give the common boundedness argument. Suppose that on an
infinite sequence of distinct marked representatives of different
components the prime classes outside the octant, after passing to a
subsequence, form a fixed set $S$ of classes together with primes whose
unit directions approach positive coordinate axes. For the fixed set
consider positive $D$ satisfying $D^2E>0$ for all $E\in S$. This is a
connected open set containing the ample classes of all the
representatives: indeed for $D_j>0$,
\[
 D^2E=\frac{k}{3}D_0D_1D_2\sum_{j=0}^2 E_j/D_j ,
\]
so the change $y_j=1/D_j$ turns these into open half-spaces. Choose
$D\in L_{\mathbb Q}$ in the original open set and rescale it to be
integral; this uses density in the marked real space and does not
require rational entries in the factor coordinates. For every remaining
prime outside the octant the same inequalities hold for this fixed $D$
on all sufficiently late members, because the limiting directions are
positive axes. For each such member, $D$ and its ample class $h$ lie
in the connected locus of these inequalities for its entire set of
primes outside the octant. Hence they belong to the same positive cone
of each $q_E$ modulo its radical, giving $DhE>0$. For primes in the
octant this inequality follows directly from the coordinates. The
other scalar tests $D^3,D^2h,Dh^2>0$ are immediate. By
Lemma~\ref{lem:lorentz-big}, applied with a rational very ample ray for
$h$, the class $D$ is big on every late member. By
\cite[Corollary~1.4]{BirkarPol} a fixed multiple $|mD|$ defines a
birational map. The functional $y=(1/D_j)_j$ is nonnegative on every
prime, and the movable part $P$ of this linear system lies in the
octant with $\sum_j P_j/D_j\le m\sum_j D_j/D_j=3m$. Thus its integral
class ranges over a finite set, and \cite[Proposition~1.1]{Wilson}
contradicts distinctness of the components.

It remains to establish the hypothesis of this argument. The orbit
sizes of the Galois action on the factors are $1+1+1$, $3$ or $1+2$.

\emph{Three rational factors.}
Use rational coordinates. For nonzero cube the three absolute
coordinates of $E$ have bounded product and fixed denominators, hence
finitely many possibilities. In the zero-cube case write $E=(p,-a,0)$
up to permutation, with $p,a>0$. The polar has rank two with radical
generated by $(p,a,0)$. Lemma~\ref{lem:three-curve-covector} gives
$0<|\eta(E)|=2p|\eta_0|=2a|\eta_1|\le2$. The nonzero coordinates in
the dual lattice are bounded away from zero in this rational basis, so
both $p$ and $a$ are bounded.

\emph{One orbit of length three.}
A rational vector on any factor hyperplane would lie on all of them, so
every nonzero rational class has nonzero cube. The functional $c$ is
nonzero, since a Ricci-flat metric on a simply connected strict
threefold has positive Chern degree on its K\"ahler class, and by
transitivity all three coefficients of $c$ in the factor basis are
nonzero. Fix $E^3=d>0$ and $c(E)=b$ from the finite lists above. After
scaling over $\overline{\mathbb Q}$ the resulting affine curve has
equations $xyz=D$ and $x+y+z=b$, with $D\ne0$. The plane cubic
$xy(b-x-y)=D$ has no line component: a line component would be
parallel to $x=0$, $y=0$ or $x+y=0$ by the leading binary cubic, and
substitution excludes all three. It is therefore geometrically
integral, and the three distinct points at infinity are smooth by the
simple roots of the leading form. Apply Siegel's theorem
\cite{SiegelIntegral} in the original rational affine plane, using
lattice coordinates. Even if the cubic has an affine singularity, the
normalization has three distinct points at infinity, and outside the
finitely many singular points each integral point has a rational lift.
The affine normalization is finite; multiply each of its finitely many
algebra generators by a fixed integer so that its monic integral
equation has coefficients in the integral coordinate ring. These
rescaled generators take rational algebraic integer values on the
lifts, hence integer values, and Siegel's theorem on the normalized
affine curve now applies. Hence only finitely many prime classes occur.

\emph{A rational factor and a quadratic orbit.}
There is a real quadratic field $K$ with embeddings $\sigma_1,\sigma_2$
such that the rational divisor space has coordinates
$(s,\sigma_1(u),\sigma_2(u))$, $u\in K$, and
$F=k s N_{K/\mathbb Q}(u)$. Choose a $K$-valued linear form for one
nonrational factor and its conjugate for the other; their independence
with $s$ gives the indicated rational isomorphism. After changing the
sign of $s$ and scaling $u$ by a field element of prescribed real
signs, the chosen ample octant has positive coordinates and $k>0$. The
denominators of $s,u$ on $L$ are bounded.

We record a bound also used for the secant case. For $E^3=0$ outside
the octant, $s(E)=0$ and $N(u_E)<0$. Write the restriction to $K$ of
the covector from \eqref{eq:split-three-curve} as
$\operatorname{Tr}(v\,\cdot)$, $v\in K$. The two coordinates of $v$ in
the real embeddings pair equally with the two coordinates of $u_E$,
because annihilation of the radical gives
\[
        \sigma_1(vu_E)=\sigma_2(vu_E)=\eta(E)/2.
\]
Thus $0<|N(v)N(u_E)|\le1$. The possible $v$ lie in the trace-dual of
the fixed full lattice $L\cap\ker s$ in $K$, and their nonzero absolute
norms are bounded away from zero. Consequently $|N(u_E)|$ is bounded
and takes only finitely many values. If $E^3>0$, both $s(E)$ and
$N(u_E)$ are nonzero, of bounded denominators and bounded product, so
each belongs to a finite set in that case as well.

Write $c(s,u)=\alpha s+\operatorname{Tr}(\beta u)$. For $\beta\ne0$,
the fixed values of $s(E)$, $N(u_E)$ and $c(E)$ determine the trace
and norm of $\beta u_E$, leaving at most two choices for $u_E$.
Suppose henceforth that $c=\alpha s$. An element of fixed nonzero norm
in a fixed fractional lattice in $K$ has only finitely many
possibilities up to totally positive norm-one units: after
multiplication by a common denominator its principal ideal has fixed
norm, and generators of a fixed ideal differ by units. A finite-index
subgroup of these units acts on $L$ through the identity on the
rational summand and multiplication on $K$. Indeed, if
$N L_0\subset L\subset N^{-1}L_0$ for $L_0=\mathbb Z\oplus\mathcal O_K$,
a unit congruent to one modulo $N^2$ preserves $L$. These changes of
marking preserve $F,c$ and the positive octant.

There are only three possible indices for the positive coordinate of
an outside prime. Passing to a subsequence, we may assume that each is
absent throughout or occurs with a fixed sign pattern for all three
coordinates, including any zero coordinate.

If some prime has $s<0$, choose such a prime $T$ and use these markings
to make it fixed on a subsequence. Its cube is nonzero, since $u_T=0$
would give $h^2T<0$. After exchanging the embeddings write
$T=(-a,P,-w)$ with $a,P,w>0$. For ample coordinates $h=(h_0,h_1,h_2)$
the inequality $h^2T>0$ gives $h_1/h_0<P/a$ and $h_1/h_2<P/w$. The
only possible prime outside the octant whose zeroth coordinate is
positive has the form $E_0=(p,-U,-V)$ with $p,U,V>0$. Its cube bound
fixes a finite range for $p$ and $UV$, and $U/p<h_1/h_0$,
$V/p<h_2/h_0$, so $U$ is bounded. If $V$ were unbounded, the projective
ample directions would tend to the positive $x_2$-axis. On its unit
vector $e_2$ one has $T e_2^2=0$ and $T^2 e_2<0$. The axis is
irrational because a nonzero field element cannot have one embedding
zero; as $q_T$ is rational and nondegenerate, $q_T(e_2,-)$ is
projective irrational, in contradiction to
Lemma~\ref{lem:surface-null-ray}. Therefore that prime is bounded. The
only other possible outside prime, whose second coordinate is positive,
is $(-b,-U,V)$ with $b\ge0$. Here $b$ and $UV$ are bounded by the
preceding norm estimates, and $U/V<h_1/h_2<P/w$; an unbounded such
prime therefore approaches the positive $x_2$-axis.

It remains to consider members on which $s\ge0$ on all primes. If a
prime with two negative field coordinates occurs, it is the unique
such prime $T=(t,-P,-w)$ with $t,P,w>0$; fix this class on a
subsequence by the same unit argument. From $h^2T>0$ we have
$h_1/h_0>P/t$ and $h_2/h_0>w/t$. The ratio $h_1/h_2$ stays bounded
above and away from zero: otherwise the corresponding projective ample
limit would be one of the two field axes, where $Te_j^2=0$ and
$T^2e_j<0$, and Lemma~\ref{lem:surface-null-ray} excludes each, as
$q_T$ is nondegenerate. If there is no such prime, arrange the same
bounds on $h_1/h_2$ by units directly: by the real quadratic unit
theorem the lattice-preserving subgroup contains a unit with first
embedding $\epsilon>1$ and second embedding $\epsilon^{-1}$, and its
powers scale the ratio by $\epsilon^{2n}$. In both cases all remaining
primes outside the octant are vertical with opposite field signs.
Their absolute field norms are bounded, and their positive coordinate
divided by the negative coordinate in absolute value is bounded below
using $h^2E>0$ and the bounds on $h_1/h_2$. Along any unbounded
subsequence their unit directions therefore approach positive
coordinate axes. There is at most one prime per positive index, as
proved above, so on a subsequence each is absent, fixed, or tends to
such an axis. The common boundedness argument now finishes the proof.
\end{proof}

\section{The Hessian and limits of ample classes}
\label{sec:polar-escape}

Fix the integral data $(L,F,c)$ and a Euclidean norm on
$L_{\mathbb R}$. All limits are taken after applying the markings. The
direction of $x\ne0$ is $x/\|x\|$, so opposite rays remain distinct.
The Hessian locus here is $\{x:\det q_x=0\}$, since
$\operatorname{Hess}F(x)=6q_x$; it is independent of the basis. We first
control a prime divisor whose norm tends to infinity.

\begin{lemma}\label{lem:varying-prime-rr}
Let $X_i$ be marked smooth projective strict Calabi--Yau threefolds
with these data, $h_i$ ample classes with $h_i\to h$, and $E_i$ prime
divisors. Suppose $n_i=\|E_i\|\to\infty$ and $E_i/n_i\to e$. If
$h^2e=0$, then $he^2\ge0$.
\end{lemma}
\begin{proof}
Suppose $he^2<0$. For any fixed real $t$, set $x=e/4+th$ and choose
integral classes $D_i$ with $\|D_i-n_i x\|$ bounded. The vanishing of
$H^2(X_i,\mathcal O_{X_i})$ lifts $D_i$ to a line bundle. Since
$h^2e=0$, both $hex=he^2/4$ and $he(e-x)=3he^2/4$ are negative, so the
restrictions of $D_i$ and $E_i-D_i$ to $E_i$ have negative degree
against $h_i$ for all large $i$. Neither has a nonzero section on the
integral surface $E_i$. Adjunction gives
$\omega_{E_i}=\mathcal O_{E_i}(E_i)$ even if $E_i$ is nonnormal, since
$E_i$ is an effective Cartier divisor on a smooth threefold, and Serre
duality thus gives $\chi(E_i,\mathcal O_{E_i}(D_i))\le0$. On the other
hand the restriction sequence and Riemann--Roch give
\[
 \chi(E_i,\mathcal O_{E_i}(D_i))
 =\tfrac16 E_i^3+\tfrac1{12}c(E_i)
      +\tfrac12 E_iD_i^2-\tfrac12 E_i^2D_i .
\]
Since $c$ is fixed, $c(E_i)=O(n_i)$. Dividing by $n_i^3$ and passing to
the limit yields
\[
             \tfrac7{96} F(e)-\tfrac14 t\,he^2\le0 ;
\]
indeed the coefficient of $F(e)$ is $1/6+1/32-1/8=7/96$, and the
quadratic term in $t$ vanishes because $h^2e=0$. This inequality cannot
hold for all positive $t$.
\end{proof}

\begin{theorem}\label{thm:unconditional-hessian}
Let $\operatorname{rk}L\ge3$. Choose marked representatives of pairwise
distinct unmarked deformation components of simply connected strict
threefolds with fixed $(L,F,c)$. If a sequence of unit ample classes on
these representatives tends to $h$, then $\det q_h=0$. The same
conclusion holds for limits of unit nef classes.
\end{theorem}
\begin{proof}
Write $h_i$ for the chosen ample classes. By approximation we may
suppose that each $h_i$ is proportional to a very ample integral class.
Suppose $Q=q_h$ is nonsingular. The Hodge index theorem and continuity
give signature $(1,\operatorname{rk}L-1)$ and $F(h)\ge0$.

We record a sign needed if $F(h)=0$. Choose $k$ with $Q(k,k)=0$ and
$Q(h,k)=1$, and write $h_i=a_i h+u_i+t_i k$ with $u_i$ in the
$Q$-orthogonal complement of $h,k$. Put $s_i=-Q(u_i,u_i)$. Here
$a_i\to1$, $t_i\to0$, and $s_i$ is a positive definite quadratic form
in $u_i$. Expanding gives
\[
 F(h_i)=3a_i^2t_i-3a_i s_i+F(u_i+t_i k),\qquad
 h_i^2h=2a_i t_i-s_i .
\]
The cubic remainder is $o(s_i+|t_i|)$. Since $F(h_i)>0$, eventually
$t_i>0$ and $s_i\le(a_i+o(1))t_i$; in particular $h_i^2h>0$.

Let $S_i$ be the closure on the unit sphere of the directions of primes
on $X_i$. The nonempty compact subsets of the sphere form a compact
space for the Hausdorff distance $d_H$. After extraction, let
$S_i\to S$ in this metric. Each $e\in S$ is approximated on every $X_i$
by an actual prime direction within $d_H(S_i,S)+1/i$, and every
subsequential limit of prime directions belongs to $S$; in particular
$h^2e\ge0$ on $S$. Let $K=\{e\in S:h^2e=0\}$. If $e\in K$ is a limit of
normalized prime classes of unbounded norm, Lemma~\ref{lem:varying-prime-rr}
gives $Q(e,e)\ge0$, whereas $Q(h,e)=0$. If $F(h)>0$, the orthogonal
space to $h$ is negative definite, which is impossible. If $F(h)=0$,
this forces $e=\pm h$. To exclude $-h$, observe that each prime divisor
$E$ has $q_E$ of positive index at most one, by restriction to a
resolution of $E$ and the surface Hodge index theorem. The same bound
holds on limits, while $q_{-h}=-Q$ has positive index at least two.

Set $K'=K$ if $F(h)>0$, and $K'=K\cup\{h\}$ otherwise. Then
$0\notin\operatorname{conv}(K')$. Indeed, a finite positive relation
among these directions could be realized on a common subsequence as
follows. Every direction occurring in the relation other than the
distinguished null direction $h$ can be approximated by unit prime
classes on each sufficiently late member, by Hausdorff convergence. The
preceding paragraph makes the classes of each such sequence bounded,
hence constant after extraction from the integral lattice. Their unit
directions are exactly the specified points and pair positively with
$h_i^2$. In the null case the distinguished vector $h$ also pairs
positively with $h_i^2$ by the sign proved above. This contradicts the
relation.

If $K'$ is nonempty, separate its compact convex hull strictly from
zero. By nonsingularity of $Q$ the separating functional has the form
$Q(v,-)$; if $K'$ is empty take $v=0$. For small $t>0$ the class
$D_0=h+tv$ satisfies $D_0he>0$ for every $e\in S$, since $Q(v,-)$ is
positive in a neighbourhood of $K$ and $h^2(-)$ is bounded away from
zero on the complement of that neighbourhood in $S$. The three numbers
$D_0 h^2,D_0^2h,D_0^3$ are positive as well; in the null case their
linear coefficients in $t$ are $Q(v,h),2Q(v,h),3Q(v,h)$, all positive
since $h\in K'$. Rational approximation, scaling and compactness now
give a single integral $D$ and $\delta>0$ such that for all large $i$,
\[
 D^3,D^2h_i,Dh_i^2>0,\qquad
 Dh_i E\ge\delta\|E\|\quad\text{for every prime }E\subset X_i .
\]
Lemma~\ref{lem:lorentz-big}, applied to the very ample multiples of
$h_i$, shows that $D$ is big on each of these members.

Choose $m$ independently of $i$ so that $|mD|$ defines a birational map,
by \cite[Corollary~1.4]{BirkarPol}. Let $P_i$ be its moving part and
$R_i$ its fixed part. The estimate on prime divisors extends to
effective divisors by the triangle inequality; applying it to a member
of $|P_i|$ and using $Dh_iR_i\ge0$ gives
\[
       \delta\|P_i\|\le Dh_i P_i\le mD^2h_i=O(1).
\]
Thus the big movable integral classes $P_i$ take only finitely many
values in $L$. The pairs $(F(P_i),c(P_i))$ range over a finite set, so
Wilson's boundedness criterion \cite[Proposition~1.1]{Wilson}
contradicts the distinctness of the deformation components. An
arbitrary sequence of unit nef classes can be approximated termwise by
unit ample classes with error tending to zero.
\end{proof}

\section{A line meeting a conic in two real points}\label{sec:ternary-secant}
\begin{theorem}\label{thm:all-nonsplit-secants}
Fix $(L,F,c)$ with $\operatorname{rk}L=3$. Suppose the plane cubic is the
union of a line and a smooth conic meeting at two distinct real points.
Then the simply connected strict threefolds with these data meet only
finitely many deformation components.
\end{theorem}

\noindent\emph{Proof of Theorem~\ref{thm:all-nonsplit-secants}.}
The proof occupies the rest of this section. The rational normal form of
Section~1 gives a primitive linear factor $s$, chosen positive on the
ample cone, and a rational axis vector $z$ with $s(z)=1$. Factoring the
indefinite binary restriction over $\mathbb R$ gives coordinates
$(s,U,V)$ with $z=(1,0,0)$ and
\[
                         F=sUV+bs^3,\qquad b\ne0 .
\]
Using the positivity of the product of the two horizontal coordinates
established in \eqref{eq:sec-index}, a simultaneous sign choice makes
both coordinates positive on a chosen ample class. We call the
coordinate plane $s=0$ horizontal, and a prime in it vertical as before.
The two axes in that plane correspond to the two points of intersection.
In the \emph{split case} both points are rational and $U,V$ may be
chosen rational. Otherwise the two points are conjugate over a real
quadratic field $K_0$: a nonsplit indefinite rational binary quadratic
form can be diagonalized as $\lambda(x^2-\Delta y^2)$ for a positive
nonsquare $\Delta\in\mathbb Q$, so $U,V$ are the two embeddings of
$x+y\sqrt{\Delta}$, up to fixed nonzero factors whose product is
$\lambda$. They need not have the same sign. We fix all sign and
ordering choices after passing to a subsequence.

Write an ample ray as $h=(1,H,K)$ and a prime as $E=(e,U,V)$. For
$x=(s,u,v)$ we have
\[
 3q_E(x,x)=3be s^2+euv+s(Uv+Vu),\qquad
 3h^2E=e(HK+3b)+KU+HV .
\]
The lower two-by-two block of $3q_E$ on $s=0$ is indefinite for
$e\ne0$: completing the product gives
\[
 3q_E(x,x)=e\left(u+\frac Ue s\right)
               \left(v+\frac Ve s\right)+(3be-UV/e)s^2 .
\]
Since $q_E$ has positive index one, the last coefficient is
nonpositive. Multiplication by $e^2>0$ gives the cube bound for either
sign of $e$. For $h$ the coefficient is strictly negative and
$F(h)=HK+b>0$. Thus
\begin{equation}\label{eq:sec-index}
 3be-UV/e\le0,\qquad E^3\ge4be^3,\qquad
 HK>\max(3b,-b).
\end{equation}
For a class in the closed movable cone with $e\ne0$ the surface index
bound of Section~\ref{sec:prelim} gives the first two inequalities of
\eqref{eq:sec-index}; the last inequality concerns ample classes. The
functional $s$ is nonnegative on the closed movable cone: otherwise its
interior would cross $s=0$ in a relatively open set, and approaching
this set with $e>0$ gives $UV\ge0$ in the limit whereas approaching it
with $e<0$ gives $UV\le0$, while the polynomial $UV$ cannot vanish on
an open subset of the plane. All statements about primes below can be
tested on very general representatives, and we choose rational ample
rays.

We recall two arithmetic consequences of the proof of
Theorem~\ref{thm:three-linear}. A mixed vertical prime $(0,U,V)$, with
$UV<0$, satisfies a fixed bound on $|UV|$, and in the split case on
both $|U|$ and $|V|$. Indeed the polar of this prime is unchanged by
the term $bs^3$, its rank is two and $E^3=0$. Once rigidity is known,
Lemma~\ref{lem:three-curve-covector} gives $\eta$ as in
\eqref{eq:split-three-curve}. On the horizontal plane the radical is the
line $Uv+Vu=0$ in coordinates $(u,v)$; if
$\eta|_{\ker s}=\alpha u+\beta v$, this yields
$\alpha U=\beta V=\eta(E)/2$. In the rational coordinates the nonzero
$\alpha,\beta$ have bounded denominators. In the field case write
$UV=\lambda N(w)$ and $\eta|_{\ker s}=\operatorname{Tr}(\xi\,\cdot)$.
Then $\sigma_1(\xi w)=\sigma_2(\xi w)=\eta(E)/2$, so
$|N(\xi)N(w)|\le1$; the trace-dual lattice bounds $|N(\xi)|$ away from
zero, independently of the sign of $\lambda$.

To see rigidity, for $b>0$ the closed movable cone lies in the closed
nonnegative octant: in its interior $e>0$ and $UV\ge3be^2>0$, so the
signs agree with those on the ample cone by connectedness. For $b<0$, a
mixed vertical class is excluded from the movable cone, since adding a
sufficiently small positive multiple of an ample class would yield a
movable class with $e>0$ and $UV<3be^2$, contrary to
\eqref{eq:sec-index}. Also, the classes with prescribed nonzero $s,UV$
and prescribed $c(E)$ form finitely many orbits under markings
preserving $(F,c)$. For rational coordinates this follows from bounded
denominators. In the quadratic-field case, when $c|_{\ker s}\ne0$ the
norm and a nonzero trace functional determine at most two points on the
horizontal conic. Otherwise the ideal-norm argument of
Section~\ref{sec:three-linear} applies, because a finite-index subgroup
of the totally positive norm-one units preserves the lattice and fixes
both $F$ and $c$.

\subsection{Negative axis coefficient}
We argue by contradiction in each sign case. An infinite collection of
deformation components gives a sequence of very general marked
representatives $X_i$, one in each of pairwise distinct unmarked
components. Every extraction and change of marking below preserves this
property.

Suppose $b=-\beta<0$. By Theorem~\ref{thm:lorentz-chern-axis} the
components on which $s$ is nonnegative on all primes of a very general
member are finite. In a hypothetical remaining infinite sequence,
choose a negative-$s$ prime $T=(-a,P,-w)$, with $a,P,w>0$, interchanging
$U,V$ if necessary. It is rigid and
\[
 4\beta a^3\le F(T)\le9,\quad Pw\ge3\beta a^2,\quad
 -6\le c(T)\le12-2F(T).
\]
Thus $a$, $Pw$ and $c(T)$ take finitely many values, by the discreteness
of $s,F,c$ and $F(T)=aPw+\beta a^3$. Fix $T$ by the preceding
arithmetic observation. Since $3h^2T=K(P-aH)-wH+3\beta a>0$, one has
$H<P/a$: otherwise $wH\ge wP/a\ge3\beta a$. If $K$ stays bounded,
$HK>\beta$ puts $(H,K)$ in a compact subset of the positive quadrant.
In the displayed coordinates $\det(3q_h)=(HK+3\beta)/4$, so a convergent
subsequence of unit ample directions would contradict
Theorem~\ref{thm:unconditional-hessian}. We may thus take
$K\to\infty$, so that the ample rays tend projectively to the positive
$V$-axis $v$.

In the quadratic-field case $q_T(v,v)=0$ and $q_T(T,v)<0$. On $\ker s$
the functional $q_T(v,-)$ is a nonzero multiple of $U$, which is
projectively irrational; this contradicts
Lemma~\ref{lem:surface-null-ray}. In the split case let $N$ be a
positive integral multiple of $v$. For a prime $E=(e,U,V)$ the sign of
$NhE$ is that of $U+eH$. If $e>0$ and $U+eH<0$, the inequality
$3h^2E=K(U+eH)+HV-3\beta e>0$ gives $HV>3\beta e$, contradicting
$UV\ge-3\beta e^2$. All negative-$s$ primes belong to the finite list
just obtained, with either ordering of the horizontal coordinates. The
orientation $U<0$, $V>0$ is eventually excluded by $h^2E>0$; in the
other orientation $H<U/|e|$ as for $T$. For $e=0$ the bound on mixed
vertical primes excludes $U<0$ by $KU+HV>0$ as $K\to\infty$. Therefore
$NhE\ge0$ on all primes, and $N^2=0$ and $Nh^2>0$.
Lemma~\ref{lem:square-zero-nef-test} makes $N$ nef, and since $NT^2<0$
the following lemma gives $c(N)>0$. A nef integral divisor of numerical
dimension one and positive Chern degree is semiample
\cite[Proposition~2.5]{DF}; this gives a fibration and contradicts the
boundedness of the fibred locus \cite[Corollary~1.2]{EFGMS}.

\begin{lemma}\label{lem:chern-null-ruling}
Let $L$ be a nef Cartier divisor on a smooth projective strict
Calabi--Yau threefold $X$. If some prime surface $T$ satisfies
$L^2T=0$ and $LT^2<0$, then $c_2(X)L>0$.
\end{lemma}
\begin{proof}
The restriction $L|_T$ is numerically nonzero, since $LT^2<0$, and it
has positive intersection with an ample class on $T$. Thus
$H^2(T,mL)=0$ for large $m$ by adjunction and duality, and surface
Riemann--Roch gives $\chi(T,mL)=\chi(\mathcal O_T)-mLT^2/2$, which
tends to infinity. Hence $h^0(T,mL)\ge\chi(T,mL)>0$ for large $m$. A
nonzero section has a nonempty divisor, since $L|_T$ is numerically
nontrivial, and the corresponding effective curve cycle has
$L$-degree $mL^2T=0$ and $T$-degree $mLT^2<0$. Let
$\overline{\mathrm{NE}}(X)$ denote the closed cone generated by
effective curves. Its intersection with $L^\perp$ is a face, since $L$
is nef. Slice this face by unit degree for an ample divisor; the slice
is compact by Kleiman's criterion. A minimum of the $T$-degree occurs
at an extreme point and is negative, and the corresponding ray is
extremal in $\overline{\mathrm{NE}}(X)$ as well. The cone and
contraction theorems apply to $(X,\epsilon T)$ for a small positive
rational $\epsilon$. All contracted curves lie on $T$, because an
effective divisor has nonnegative degree on curves it does not contain;
thus the contraction is birational. For this contraction a positive
multiple of $L$ descends. In fact $L-(K_X+\epsilon T)$ is relatively
ample, so relative basepoint freeness makes $L$ relatively semiample;
it is numerically trivial on each contracted fibre, and the induced
morphism is constant on connected fibres, hence factors through the
base.

If the contraction is small, perform the $T$-negative flop. The
transform of $L$ is nef by descent and integral on the smooth flopped
threefold \cite{KollarFlops}. Since $L$ has degree zero on the
flopping ray, \eqref{eq:flop-laws} and polarization preserve $L^2T$,
$LT^2$ and $c_2 L$. Repeat with the strict transforms. Each step is a
log flip for the transform of the same klt pair $(X,\epsilon T)$, so
termination in dimension three \cite{KMBook} gives a divisorial
contraction $p:Y\to Z$ with unique exceptional prime $T'$, the transform
of $T$. By the same descent argument $L=p^*A$ numerically for a
rational Cartier class $A$. The image of $T'$ is a curve $C$, since
$L|_{T'}$ is nonzero. The class $A$ is nef and $AC>0$, since $AC=0$
would make its pullback numerically trivial on the exceptional surface.

The nowhere vanishing top form on $Y$ has divisor zero on $Z$, so
$K_Z$ is Cartier, $p$ is crepant and $Z$ is canonical. The generic point
of $C$ is singular on $Z$, since an exceptional divisor of discrepancy
zero cannot be centred in the smooth locus. By \cite[Proposition~9.4]{GKKP}
there are linear quotient charts without quasi-reflections away from a
finite set. At a general point of $C$ the stabilizer fixes the lifted
curve pointwise, since a nontrivial action on a curve has discrete
fixed locus, and the top form gives determinant one on the transverse
plane. The local model is therefore a disc times a Du Val surface
singularity, and the transverse type is locally constant on a dense
open subset of the curve. For any sufficiently ample Cartier class $B$
on $Z$, a general surface in $|B|$ is smooth away from its transverse
intersections with $C$ and has Du Val points there. Its inverse image on
$Y$ is the minimal resolution, by Bertini and crepancy. Write $J$ for
the exceptional tree of the generic transverse Du Val singularity,
$e(J)$ for its topological Euler characteristic and $G$ for the finite
group defining that surface singularity, and write $\widehat c_2(T_Z)$
for the orbifold second Chern class, computed on the quotient charts in
codimension two. Surface adjunction and orbifold Gauss--Bonnet give
\[
       c_2(Y)p^*B-\widehat c_2(T_Z) B
            =(e(J)-1/|G|)\,B C.
\]
Indeed the orbifold Euler number counts a quotient point with weight
$1/|G|$, whereas its resolution contributes $e(J)$, and the normal line
to the section contributes the same term on both sides by adjunction.
More precisely, both threefold Chern numbers are obtained from the
corresponding surface Euler numbers by subtracting $B^3$, since the
canonical class of the threefold is trivial. A general section meets
$C$ in $BC$ points of the generic transverse type, so by linearity the
formula holds for $A$. Generic semipositivity and $c_1=0$ make the
reflexive cotangent sheaf, and hence its dual, slope semistable for
every ample polarization. The orbifold Bogomolov inequality gives
$\widehat c_2(T_Z)B\ge0$ for ample $B$, and then for nef $A$ by
continuity \cite[Remark~1.5, Proposition~2.9 and (2.3.2)]{LuTajiOrb}.
As $e(J)>1/|G|$ and $AC>0$, the comparison gives $c_2(Y)L>0$, and flop
invariance proves the assertion on $X$.
\end{proof}

\subsection{Positive axis coefficient and the horizontal boundary}
Suppose $b>0$. We first locate a distinguished prime. Write
$z=(1,0,0)$ and $\theta(e,U,V)=KU+HV$. If there is no prime with $e>0$
and $U,V<0$, then \eqref{eq:sec-index} implies $\theta(E)>0$ for $e>0$.
For $e=0$ this follows from $h^2E>0$, and for $e<0$ we have
$\theta(E)>|e|(HK+3b)>6b|e|$. Thus $zhE=be+\theta(E)/6>0$ on every
prime. Also $z^3,z^2h,zh^2>0$, so Lemma~\ref{lem:lorentz-big} makes $z$
big, contrary to $\theta(z)=0$ and positivity of $\theta$ on the
interior of the pseudoeffective cone. There is therefore a rigid prime
$T=(t,-p,-q)$ with $t,p,q>0$. Put $g=3b/(HK)<1$, $r=p/(tH)$ and
$l=q/(tK)$. The Schur and ample-square inequalities read $rl\ge g$ and
$r+l<1+g$. Since $(1-r)(1-l)>0$ and $1+g<2$, both $r,l$ are less than
one, and the product bound makes both greater than $g$. Two such primes
would have mixed product with $h$ of the sign of
\[
 2g-(r+l'-rl')-(r'+l-r'l)<0,
\]
since $r+l'-rl'=r+(1-r)l'>g$ and similarly for the second term, which
is impossible for distinct primes. In particular $H>p/t$ and $K>q/t$.
The inequalities $4bt^3\le T^3\le9$ and $-6\le c(T)\le12-2T^3$ give
finitely many choices for $T$ up to marking, so we fix $T$ on the
sequence from now on.

\begin{lemma}\label{lem:sec-horizontal}
For a sequence of pairwise distinct components with the fixed prime
$T$, no limiting ample direction lies on $s=0$.
\end{lemma}
\begin{proof}
Suppose to the contrary that at least one of $H_i,K_i$ tends to
infinity. All other positive-$s$ primes lie in the positive octant. For
a prime $E=(-a,B,C)$ of negative $s$ the Schur and rigid-cube bounds
give
\begin{equation}\label{eq:sec-product-bound}
 -b-9/a^3\le BC/a^2\le3b,\qquad BK_i+CH_i>a(H_iK_i+3b).
\end{equation}
Vertical mixed primes have bounded $|UV|$, and there is at most one of
each vertical sign pattern, since any two of the same pattern have
negative mixed intersection with an ample class.

For negative-$s$ primes put $r=B/(aH_i)$, $l=C/(aK_i)$ and
$g=3b/(H_iK_i)<1$. Then $r+l>1+g$ and $rl\le g$, so $(1-r)(1-l)<0$:
exactly one of $r,l$ exceeds one and the other is less than $g$. There
is at most one prime of each kind, since if $r,r'>1$ and $l,l'<g$ then
their mixed degree has the sign of
$2g-(r+l'-rl')-(r'+l-r'l)<0$, each parenthesis exceeding one; the other
case is symmetric. These bounds hold over either field. After
subsequence extraction, each of the two negative-$s$ cases and the two
mixed vertical sign patterns is absent throughout, represented by one
fixed lattice class, or represented by classes whose norms tend to
infinity, by discreteness of the lattice.

In the quadratic-field case $H_i/K_i$ stays in a compact subinterval of
$(0,\infty)$: otherwise a subsequence tends to a horizontal axis $v$,
where $q_T(v,v)=0$, $q_T(T,v)<0$, and $q_T(v,-)$ on $\ker s$ is a
nonzero multiple of an irrational factor, contrary to
Lemma~\ref{lem:surface-null-ray}. Thus both $H_i,K_i$ tend to infinity
and the normalized ample limit is $(0,H,K)$ with $H,K>0$. Its square is
a positive multiple of $s$. No fixed negative-$s$ prime can occur, and
every limiting unit direction of negative-$s$ primes is horizontal by
ample-square nonnegativity. The product bound in
\eqref{eq:sec-product-bound} places it on an axis, and the second
inequality together with the bounded ratios forces its orientation to
be positive. The same assertion holds for all unbounded vertical mixed
primes. There are only finitely many fixed exceptions after extraction,
namely $T$ and the bounded vertical mixed primes. Choose
$D\in L_{\mathbb Q}$ in a connected component of the positive-coordinate
locus cut out by $D^2E>0$ for those exceptions that contains infinitely
many of the $h_i$. Such a component exists because this open
semialgebraic set has only finitely many connected components and
rational classes are dense. Keep those indices. The surface index
theorem gives $Dh_iE>0$ for the fixed exceptions. The two positive
horizontal axes pair strictly positively with $D$ and with $(0,H,K)$,
so both $Dh_iE$ and $D^2E$ are positive for all remaining primes
outside the octant on late members. For primes in the closed
nonnegative octant both pairings are positive by the coordinate
formulas.

For the split case, after interchanging factors take $K_i\to\infty$ and
$K_i\ge H_i$. For $C>aK_i$, \eqref{eq:sec-product-bound} yields
$|B|=O(a/K_i)$, so its direction tends to the positive $V$-axis. For
each fixed $D=(1,H_D,K_D)$ of positive coordinates one has $D^2E>0$
eventually, and
\begin{equation}\label{eq:sec-mixed-test}
 6Dh_iE=C(H_i+H_D)+B(K_i+K_D)
               -a(H_DK_i+K_DH_i+6b)>0
\end{equation}
eventually. In fact for some fixed $C_0$ we have $|B|\le C_0a/K_i$, so
the right side of \eqref{eq:sec-mixed-test} is at least
\[
 a\bigl[H_i(K_i-K_D)-6b-C_0(1+K_D/K_i)\bigr],
\]
which is positive since $H_i>p/t$. For $B>aH_i$ an unbounded sequence
must satisfy $B/a\to\infty$ after extraction: otherwise $H_i,B/a,C/a$
would be bounded with $B/a$ bounded below away from zero, and its
limiting prime direction $e$ would satisfy $s(e)U(e)<0$; the unit ample
directions would then approach the $V$-axis $v$ with $v^2e=0$ and
$ve^2<0$, contrary to Lemma~\ref{lem:varying-prime-rr}. Thus these
unbounded primes approach the positive $U$-axis and $|C|/a=O(a/B)$. In
\eqref{eq:sec-mixed-test} the positive term $BK_i$ dominates, since
$K_i\ge H_i$ and $B/a\to\infty$; also $D^2E>0$ eventually.

Pass to a subsequence with $H_i$ bounded or tending to infinity. In the
bounded case a negative-$s$ prime with $B>aH_i$ and bounded norm has a
fixed class after extraction, and for it $B/a>H_i>p/t$. Choose rational
$H_D>p/t$, with $H_D<B/a$ if this prime is present, and take $K_D$
sufficiently large. The coefficients of $K_D$ in $3D^2E$ are $tH_D-p>0$
for $T$ and $B-aH_D>0$ for the fixed negative-$s$ prime; the same
coefficients multiply $K_i$ in $6Dh_iE$, up to bounded terms. Every
fixed vertical mixed prime must have $U>0$, so this choice of $K_D$ also
gives both strict tests on those primes. If $H_i\to\infty$, there is no
bounded negative-$s$ prime. Choose the positive rational ratio
$H_D/K_D$ in the same interval as the ratios $H_i/K_i$ for all the
finitely many strict tests $U+(H_i/K_i)V>0$ from the fixed vertical
primes, and multiply both coordinates by a sufficiently large fixed
positive integer. This gives
$3D^2T=tH_DK_D-pK_D-qH_D+3bt>0$. Then $UK_D+VH_D>0$ and
$U(K_i+K_D)+V(H_i+H_D)>0$. For $T$ the mixed test contains the terms
$K_i(tH_D-p)+H_i(tK_D-q)$ and a fixed constant. This provides a single
$D$ in the split case as well.

In both cases $D^3,D^2h_i,Dh_i^2>0$ by positivity of coordinates. After
scaling $D$ to be integral, Lemma~\ref{lem:lorentz-big} makes it big,
and $D^2$ is nonnegative on all primes on all late members. For a fixed
birational multiple supplied by \cite[Corollary~1.4]{BirkarPol}, the
moving part $P_i$ lies in the closed nonnegative octant. All
coefficients of $D^2$ are strictly positive, so it has a positive
minimum on the unit section of that octant. Thus $D^2P_i\le mD^3$
bounds the lattice classes of the $P_i$, contradicting
\cite[Proposition~1.1]{Wilson}.
\end{proof}

\subsection{The limiting polar and the numerical class of the prime}
We continue with $b>0$ and the same fixed $T=(t,-p,-q)$.
Lemma~\ref{lem:sec-horizontal} bounds $H_i,K_i$ from above, since any
unbounded subsequence would have a further subsequence tending
projectively to $s=0$; they are bounded below by $p/t,q/t$. Pass to
$h_i\to h=(1,H,K)$. In our coordinates
$\det(3q_{h_i})=(H_iK_i-3b)/4$, so
Theorem~\ref{thm:unconditional-hessian} gives $HK=3b$. Now
\[
 2t\ \ge\ \frac pH+\frac qK
 \ \ge\ 2\sqrt{\frac{pq}{HK}}\ \ge\ 2t .
\]
The first inequality follows by taking the limit of $h_i^2T>0$, and the
last uses $pq\ge3bt^2$. Thus $p/H=q/K=t$, and substitution gives
\begin{equation}\label{eq:sec-wall}
\begin{gathered}
 h=(1,p/t,q/t)=2z-T/t,\qquad F(h)=4b,\qquad F(T)=4bt^3,\\
 3q_h(x,x)=\bigl(u+(p/t)s\bigr)\bigl(v+(q/t)s\bigr),\\
 3q_T(x,x)=t\bigl(u-(p/t)s\bigr)\bigl(v-(q/t)s\bigr).
\end{gathered}
\end{equation}
Both forms have rank two with one positive and one negative eigenvalue,
and their radicals are $\mathbb RT$ and $\mathbb Rh$ respectively. In
particular $h$ is rational even when the two horizontal axes are
irrational, since $z$ is rational.

The prime $T$ is characterized by its signs, independently of the ample
class on a given member. The preceding argument therefore applies to
every choice of ample rays on this subsequence with the same markings:
all have the unique limit $\mathbb R_{>0}h$. The same is true of nef
rays, since each unit nef class on $X_i$ can be approximated within
$1/i$ by a unit ample direction. In particular, such a sequence of nef
classes can eventually be normalized by $s=1$.

\begin{lemma}\label{lem:sec-pairs}
On the assumed sequence one has
\[
 (F(T),c(T))\in\{(1,-2),(8,-4)\}.
\]
\end{lemma}
\begin{proof}
We first find a sequence of prime classes $E_i$ with
$n_i=\|E_i\|\to\infty$ and $h^2E_i/n_i\to0$. The count at the start of
the proof of Lemma~\ref{lem:sec-horizontal} did not require that either
ample coordinate tend to infinity. Outside the closed nonnegative
octant there are at most five primes on each member, namely $T$, at
most two mixed vertical primes and at most two primes with $s<0$; they
are rigid since the movable cone lies in the octant. Order them by
these cases. After extraction every occurring class is either fixed or
has norm tending to infinity and a convergent unit direction, and in
each case the limiting direction $e$ satisfies $h^2e\ge0$.

Suppose $h^2e>0$ for every unbounded sequence in this finite list.
Choose an open ball about $h$ contained in the positive octant,
sufficiently small that $D^2e,DD'e>0$ for all $D,D'$ in the ball and
every such $e$. For the fixed prime classes $E$ further impose
$D^2E>0$. The resulting open semialgebraic set contains all late $h_i$
and has finitely many connected components. Choose a rational $D$ in a
component containing infinitely many $h_i$ and keep those indices. The
surface index theorem gives $Dh_iE>0$ on the fixed classes, since the
two vectors lie in the same component of $q_E>0$. Both tests persist on
the unbounded classes by convergence, and hold throughout the nonzero
octant by the coordinate formulas. As at the end of
Lemma~\ref{lem:sec-horizontal}, $D$ gives bounded big movable integral
classes, a contradiction. This proves the assertion.

Take the resulting limit $E_i/n_i\to e$. By
Lemma~\ref{lem:varying-prime-rr}, $he^2\ge0$. In the quotient by
$\mathbb RT$ the orthogonal complement of $h$ for $q_h$ is negative
definite, so $h^2e=0$ forces $e\in\mathbb RT$. Since $E_i^3\le9$
whereas $F(T)>0$, necessarily $e=-T/\|T\|$.

For each $E_i$ let $a$ be its final exceptional cube and $K_1$ the sum
of all its weights in \eqref{eq:rigid-weights}. The identities
$a=(12-c(E_i))/2+K_1$ and $a\le9$ give
$0\le K_1\le(c(E_i)+6)/2$. Thus
\[
 F(E_i)\ \ge\ \frac{12-c(E_i)}2-
                    \left(\frac{c(E_i)+6}2\right)^3 .
\]
Divide by $n_i^3$ and multiply the limit by $\|T\|^3$: we obtain
$-F(T)\ge c(T)^3/8$, hence $c(T)\le-2F(T)^{1/3}<0$. Of the four pairs
in \eqref{eq:negative-chern-pairs}, this excludes $(7,-2)$. The pair
$(9,-6)$ would give $\operatorname{rank}q_T+F(T)=11$, contrary to
Lemma~\ref{lem:rigid-hessian-rank}.
\end{proof}

\subsection{The directed flops of the distinguished prime}
\label{sec:one-flop}
Fix one of the very general representatives. Run the program of
Section~\ref{sec:prelim} directed by the strict transforms of $T$, and
write it as
\[
 X=X^{(0)}\dashrightarrow X^{(1)}\dashrightarrow\cdots
 \dashrightarrow X^{(m)}=Y\xrightarrow{\ p\ } Z .
\]
The $m$ small steps are elementary flops, and the last morphism is a
primitive divisorial contraction of the transform $S\subset Y$ of the
prime. We use $T$ for its lattice class on every model and put $a=S^3$
on $Y$; in particular $a$ need not equal $F(T)$.

\begin{lemma}\label{lem:one-flop}
For this program $m\le1$. The following table lists the possible
numerical data. The multiset $\mathcal K$ includes the multiplicities
in the flop formula, and the final column describes $p|_S$.
\[
\begin{array}{ccccc}
 (F(T),c(T))&a&\mathcal K&m& S\longrightarrow p(S)\\ \hline
 (1,-2)&9&\{2\}&1&\mathbb P^2\longrightarrow\mathrm{pt}\\
 (8,-4)&9&\{1\}&1&\mathbb P^2\longrightarrow\mathrm{pt}\\
 (8,-4)&8&\varnothing&0&\text{smooth ruling over }\mathbb P^1
\end{array}
\]
\end{lemma}
\begin{proof}
At step $\nu$ let $\eta_\nu$ be the primitive integral covector of the
contracted ray on $X^{(\nu-1)}$, with the effective sign. For every $j$
with $n_{\nu,j}>0$ in \eqref{eq:flop-laws}, enter
\[
     k_{\nu,j}=-j\eta_\nu(T)
\]
in $\mathcal K$ exactly $n_{\nu,j}$ times. These entries are positive
integers, since the current divisor is Cartier and strictly negative on
the ray. Every nontrivial step has some $n_{\nu,j}>0$ by the local
curve count in \cite[\S1, (1)]{Wilson}. Hence
\begin{equation}\label{eq:sec-count}
 m\le|\mathcal K|=\sum_{\nu,j}n_{\nu,j},\qquad
 K_1=\sum_{k\in\mathcal K}k,\qquad K_3=\sum_{k\in\mathcal K}k^3 .
\end{equation}
A weight records an intersection degree, and its size alone does not
determine the number of steps. Summing the two changes in
\eqref{eq:flop-laws} and using $c_2(Y)S=12-2a$ yields
\[
 K_1=a-6+c(T)/2,\qquad K_3=a-F(T),\qquad a\le9.
\]

For $(1,-2)$ we have $K_1=a-7\le2$ and $K_3-K_1=6$. For positive
integers $k$, the difference $k^3-k$ is zero at one, six at two and at
least twenty-four thereafter. Exactly one weight equals two, and it
accounts for the entire sum $K_1$, forcing $a=9$; two weights equal to
one would give $K_3-K_1=0$. For $(8,-4)$ one has
$0\le K_1=K_3=a-8\le1$, giving either $\mathcal K=\varnothing$ or
$\mathcal K=\{1\}$. By \eqref{eq:sec-count} a singleton requires
exactly one step, with exactly one nonzero $n_{\nu,j}$, equal to one,
while an empty multiset requires $m=0$.

A cube of nine is possible only for a plane contracted to a point
\cite[\S2]{Wilson}. In the remaining case $Y=X$ and $a=8$. If $p(S)$
were a point, all curves on $S$ would lie on the same contracted ray;
every class in the two-dimensional annihilator of that ray would
restrict to zero numerically on $S$, giving a plane in the radical of
$q_T$, contrary to \eqref{eq:sec-wall}. Thus $p(S)$ is a smooth
rational curve; here we use the very general choice of $X$ itself. The
only nonnormal type~$\mathrm{III}_0$ surface persisting under general
deformation has cube seven \cite[\S2]{Wilson}. For the normal conic
bundle $S\to C$, adjunction gives $K_S^2=a$, and
\cite[Lemmas~3.1--3.2]{WilsonConics} gives
\[
 8(1-g(C))-K_S^2
     =\sum_{r\ge0}(r+1)\alpha_r+\sum_{l\ge2}l\beta_l .
\]
Here $\alpha_r$ counts reducible fibres consisting of two lines and
$\beta_l$ counts double lines, with the indices of the cited
classification, and each singular fibre contributes a strictly positive
defect. The left side is zero, so all fibres are smooth; as a conic
bundle the morphism is flat, hence smooth in this case. This gives the
asserted ruling over $\mathbb P^1$.
\end{proof}

The bound applies to the $T$-directed program under the numerical
restrictions of Lemma~\ref{lem:sec-pairs}. The argument for $b<0$ in
Lemma~\ref{lem:chern-null-ruling} uses only termination of the directed
flops.

\subsection{The common divisor plane after contraction}
\label{sec:common-plane}
Return to the sequence, passing to one row of Lemma~\ref{lem:one-flop}.
Write $S_i\subset Y_i$ and $p_i:Y_i\to Z_i$ for the exceptional surface
and its contraction. The markings transport across the small
modifications by strict transform. On $Y_i$ let $f_i$ denote degree on
a line in $S_i$ in the plane case, or on a fibre of its ruling in the
curve case. By adjunction $S_i|_{S_i}=K_{S_i}$, so
\[
 d=-f_i(T)=
 \begin{cases}
 3 & \text{for the plane},\\
 2 & \text{for the ruling}.
 \end{cases}
\]
In either case $\ker f_i$ is complementary to $\mathbb RT$.

\begin{lemma}\label{lem:fixed-plane}
After extraction the cubic $F'$ and Chern functional $c'$ on $Y_i$, the
covector $f=f_i$ and the plane $W=\ker f$ are fixed. Writing $q'_x$
for the polar on $Y_i$, we have
\[
 h\in W,\qquad q'_h=q_h,\qquad
 \operatorname{sign}(q'_h|_W)=(1,1),\qquad F'(h)=4b>0 .
\]
There exist rational classes $a_i\in W$ converging to $h$ that are
pullbacks of ample rational classes on $Z_i$.
\end{lemma}
\begin{proof}
First suppose there is one flop. Write $\gamma_i=j\eta_i$ for the
covector of its unique contribution on $X_i$. Set $k=2$ in the first row
of the table and $k=1$ in the second. Then $\gamma_i(T)=-k$ and
\begin{equation}\label{eq:sec-one-change}
 F'_i=F-\gamma_i^3,\qquad c'_i=c+2\gamma_i,\qquad
 q_T=f_i^2-k\gamma_i^2 .
\end{equation}
Here powers of a covector denote products of its values. Indeed
$q'_{i,T}=q_T+k\gamma_i^2$, and the intersection of two divisors on
the exceptional plane is the product of their line degrees. The factor
$j$ is carried throughout; for $k=2$ the equality $-j\eta_i(T)=2$
permits either $j=1$ or $j=2$.

Since $q_T$ has rank two, $f_i$ and $\gamma_i$ are independent and
their common kernel is $\mathbb Rh$. They give an isometry
\[
 (L_{\mathbb R}/\mathbb Rh,q_T)\longrightarrow
       (\mathbb R^2,x^2-ky^2),\qquad [D]\longmapsto
             (f_i(D),\gamma_i(D)).
\]
Each sends $[T]$ to $(-3,-k)$ of square $9-k^3=F(T)>0$. Two such maps
differ by an isometry fixing this vector, which acts by a sign on the
orthogonal line. There are therefore at most two pairs, and we may fix
both covectors. Equation~\eqref{eq:sec-one-change} fixes $F',c'$ and
gives $q'_h=q_h$ because $\gamma_i(h)=0$.

Choose a nonzero rational class $w_i$ pulled back from an ample class on
the common small contraction target. Its transforms are nef on both
$X_i$ and $Y_i$. By the nef limit on $X_i$ we may normalize $s(w_i)=1$
for large $i$, and then $w_i\to h$. On $Y_i$ choose rational ample
$b_i$ with $\|b_i-w_i\|<1/i$ and set
\[
                a_i=b_i+\frac{f(b_i)}3 T .
\]
This tends to $h$ since $f(h)=0$. The class $a_i$ has degree zero on
curves in $S_i$ and positive degree on all other curves, as $S_i$ is
effective. It descends by the line bundle argument in
Lemma~\ref{lem:weil-descent} below, which uses only the geometry of
$p_i$. For ample $A_i$ on $Z_i$ and sufficiently small $\epsilon_i>0$,
$b_i-\epsilon_i p_i^*A_i$ is ample; applying the same curve test gives
that $a_i-\epsilon_i p_i^*A_i$ is nef. Pullback detects nefness, since a
curve downstairs is dominated by a curve upstairs, obtained by cutting
a dominating component of its inverse image. Thus the descended class
is the sum of a nef class and an ample class.

Now suppose $Y_i=X_i$, so $F'=F$ and $c'=c$. The restriction to $S_i$
of a divisor of fibre degree zero is numerically a multiple of a fibre,
hence $q_T$ vanishes identically on $\ker f_i$. In the quotient by
$\mathbb Rh$ a totally isotropic subspace has dimension at most one.
Consequently $\ker f_i$ contains $\mathbb Rh$ and is the inverse image
of one of the two isotropic lines. Pass to a fixed plane; the equality
$f_i(T)=-2$ then fixes $f_i$. Take pullbacks of rational ample rays
from $Z_i$: they are nef on $X_i$ and so, after normalizing by $s=1$,
give the required $a_i\to h$.

Finally $W$ complements $\operatorname{rad}q_h=\mathbb RT$ in both
cases, and $h\in W$. This proves the signature and cube assertions by
\eqref{eq:sec-wall}.
\end{proof}

The same argument determines the splitting field in each row. Since
$s(h)=1$, the rational plane $\ker s$ identifies with
$L_{\mathbb Q}/\mathbb Qh$, and there $3q_T=tUV$. In the plane case the
null directions of $x^2-ky^2$ are rational for $k=1$ and defined over
$\mathbb Q(\sqrt2)$ for $k=2$. In the ruled case $W/\mathbb Rh$ gives a
rational null line, so the other is rational as well. These are
necessary conditions on the rows of the table, and we shall treat all
rows at once.

\subsection{Riemann--Roch for Weil divisors on the contracted model}
\label{sec:contract-plane-secant}
Fix one contraction $p:Y\to Z$ from Lemma~\ref{lem:one-flop}. We
suppress the subscript $i$ and keep $S$ for the exceptional surface and
$T$ for its class. We first prove descent for line bundles of fibre
degree zero; this gives a uniform bound on the Cartier index and makes
it possible to compute the Euler characteristic by rounding a rational
pullback on $Y$.

The target is normal. A nowhere vanishing three-form on $Y$ gives a
rational top form on $Z$ with divisor zero, since $p$ is an isomorphism
over every codimension-one point of $Z$. Thus $K_Z$ is Cartier, $p$ is
crepant, and $Z$ has canonical singularities. We compute all Chern terms
on the smooth threefold $Y$.

\Needspace{8\baselineskip}
\begin{lemma}\label{lem:weil-descent}
A line bundle on $Y$ descends to $Z$ if and only if its $f$-degree is
zero. In particular $W=p^*N^1(Z)_{\mathbb R}$, and the numerical
pullbacks of integral Cartier divisors form the lattice
$\Lambda=W\cap L$. For any integral Weil divisor $B$ on $Z$ with strict
transform $\widetilde B$, the divisor $dB$ is Cartier and, as rational
divisors,
\begin{equation}\label{eq:sec-pullback}
 V_B:=p^*B=\frac1d p^*(dB)
       =\widetilde B+\frac{f(\widetilde B)}{d}S .
\end{equation}
Consequently $[V_B]\in d^{-1}\Lambda$.
\end{lemma}
\begin{proof}
Every pullback has degree zero on contracted curves. Conversely let
$\mathcal A$ be a line bundle of degree zero. Its restriction to the
plane is trivial. In the ruled case let $\pi:S\to C$ denote the ruling:
the restriction to each fibre is trivial, so cohomology and base change
make $\pi_*(\mathcal A|_S)$ a line bundle and the evaluation of its
pullback an isomorphism. In either case $\mathcal A|_S$ is trivial
locally over $Z$.

The contracted curves span one ray and $f(S)=-d<0$, so $-S$ and
$\mathcal A(-S)$ are relatively ample by the relative Kleiman
criterion. Relative Kawamata--Viehweg vanishing on the smooth $Y$ with
$K_Y\sim0$ gives $R^1p_*(\mathcal A(-S))=0$, hence the restriction
$p_*\mathcal A\to p_*(\mathcal A|_S)$ is surjective. Near each point of
the centre a local generator on $S$ lifts, after shrinking, to a section
of $\mathcal A$, whose zero set misses the entire fibre. The image of
that zero set is closed by properness, so the lift trivializes
$\mathcal A$ over a smaller neighbourhood. Away from the centre $p$ is
an isomorphism. The transition functions and their inverses descend
because $p_*\mathcal O_Y=\mathcal O_Z$, and they define a line bundle on
$Z$ whose pullback is $\mathcal A$. This proves the lattice assertion,
since every class in $L$ is represented by a line bundle on $Y$ and the
integral kernel of $f$ spans $W$.

Apply descent to the line bundle of
$D_0=d\widetilde B+f(\widetilde B)S$. It has degree zero, and via the
pullback isomorphism the rational section with divisor $D_0$ comes from
a rational section downstairs, since the function fields agree. The
divisor of this section is $p_*D_0=dB$. Thus $dB$ is Cartier and its
pullback as a divisor is exactly $D_0$, giving
\eqref{eq:sec-pullback}.
\end{proof}

For an integral Weil divisor $B$, the divisorial sheaf $\mathcal O_Z(B)$
consists locally of zero and of rational functions $g$ with
$\operatorname{div}_Z(g)+B\ge0$. Put
$\chi_Z(B)=\chi(Z,\mathcal O_Z(B))$. Define the residue $j(B)$ by
\[
 0\le j(B)<d,\qquad j(B)\equiv f(\widetilde B)\pmod d .
\]
It is additive modulo $d$. By \eqref{eq:sec-pullback}, a Cartier divisor
has residue zero; conversely, if $j(B)=0$ then $V_B$ is integral of
degree zero, and the rational section argument in the lemma shows that
$B$ is Cartier. Thus the Cartier index of $B$ on $Z$ is
$d/\gcd(d,j(B))$. The integer $d$ is a common bound, without any
assumption that all residues occur.

We also write $V_B$ for its numerical class. Let $G=F'|_W$. Products of
divisors downstairs are computed on their rational pullbacks by the
projection formula; in particular $B^3=G(V_B)$. On $Y$ all products in
the rest of the proof use $F'$. The restrictions of pullbacks to $S$
come from a point or a curve, so that
\begin{equation}\label{eq:sec-products}
 T W W=0,\qquad
 T^2 V_B=
 \begin{cases}
 0&\text{for the plane},\\
 -2\deg_C B&\text{for the ruling}.
 \end{cases}
\end{equation}
Here $\deg_C B=d^{-1}\deg(\mathcal O_Z(dB)|_C)$ is defined even if the
support of $B$ contains $C$. The second equality follows from
$S|_S=K_S$ and the degree $-2$ of $K_S$ on a ruling fibre.

\Needspace{15\baselineskip}
\begin{proposition}\label{prop:sec-weil-rr}
For every integral Weil divisor $B$ on $Z$, with $j=j(B)$,
\begin{equation}\label{eq:sec-singular-rr}
\begin{aligned}
 \chi_Z(B)={}&\frac{G(V_B)}6+\frac{c'(V_B)}{12}
                 +\frac{j^2}{2d^2}T^2V_B\\
             &-\frac{j^3}{6d^3}F'(T)-\frac{j}{12d}c'(T).
\end{aligned}
\end{equation}
In particular the correction to the first two terms is
\[
\begin{array}{lccc}
 &j=0&j=1&j=2\\ \hline
 S\simeq\mathbb P^2,\ d=3 &0&1/9&-1/9\\
 S\to C,\ d=2 &0&-\deg_C B/4&\text{---}
\end{array}
\]
with $c'=c_2(Y)\cdot(-)$ in both rows.
\end{proposition}
\begin{proof}
Consider the integral divisor on $Y$ given by
\begin{equation}\label{eq:sec-round}
 B^\flat=\lfloor V_B\rfloor
  =\widetilde B+\left\lfloor\frac{f(\widetilde B)}d\right\rfloor S
  =V_B-\frac jd S .
\end{equation}
This equality also holds for negative $f(\widetilde B)$, since $j$ is
the least nonnegative residue. On any open set in $Z$ and its inverse
image, a nonzero rational function satisfies
\[
 \begin{aligned}
 \operatorname{div}_Z(g)+B\ge0
 &\ \Longleftrightarrow\
       \operatorname{div}_Y(g)+V_B\ge0\\
 &\ \Longleftrightarrow\
       \operatorname{div}_Y(g)+B^\flat\ge0 .
 \end{aligned}
\]
For the forward implication multiply by $d$ and pull back an effective
Cartier divisor; the reverse implication follows by pushing forward. The
last equivalence uses integrality of the principal divisor. Thus
$p_*\mathcal O_Y(B^\flat)=\mathcal O_Z(B)$.

We have $f(B^\flat)=j\ge0$, so $B^\flat$ is $p$-nef, and it is $p$-big
since the generic fibre of the birational morphism $p$ is a point.
Relative Kawamata--Viehweg vanishing gives
$R^l p_*\mathcal O_Y(B^\flat)=0$ for $l>0$. Leray and smooth threefold
Riemann--Roch, using $K_Y\sim0$, now give
\[
 \chi_Z(B)=\chi(Y,\mathcal O_Y(B^\flat))
          =\frac{(B^\flat)^3}{6}+\frac{c'(B^\flat)}{12}.
\]
The constant term vanishes by Serre duality. By \eqref{eq:sec-products}
the term linear in $j$ in the cubic expansion vanishes, leaving
\[
 (B^\flat)^3=G(V_B)+3(j/d)^2T^2V_B-(j/d)^3 F'(T).
\]
Substitution proves \eqref{eq:sec-singular-rr}. For the plane,
$(F'(T),c'(T))=(9,-6)$ gives $j/6-j^3/18$. For the ruling,
$(F'(T),c'(T))=(8,-4)$ and $j=1$ give cancelling constants
$-1/6+1/6$ and the term $T^2V_B/8=-\deg_C B/4$.
\end{proof}

\subsection{Prime surfaces on the contracted model}
The linear term in the second row of the table matters when restricting
to a prime containing the centre. We keep it in the following vanishing
argument.

\begin{lemma}\label{lem:sec-surface-vanishing}
Let $E\subset Z$ be a prime surface with its reduced structure, $D$ a
Cartier divisor and $A$ an ample Cartier divisor. Set $j=j(-E)$ and
$\chi_E(D)=\chi(E,\mathcal O_E(D))$. Then
\begin{equation}\label{eq:sec-surface-rr}
 \chi_E(D)-\chi_E(0)
   =\frac{ED^2-E^2D}{2}-\frac{j^2}{2d^2}T^2V_D .
\end{equation}
If $AED<0$, then $H^0(E,\mathcal O_E(D))=0$. If $AE(E-D)<0$, then
$H^2(E,\mathcal O_E(D))=0$.
\end{lemma}
\begin{proof}
On the normal variety $Z$, $\mathcal O_Z(-E)$ is the prime ideal of $E$:
a regular function vanishes on the integral surface precisely when it
vanishes at its generic point. Tensoring the ideal sequence by the
invertible sheaf of $D$ gives
\[
 0\longrightarrow\mathcal O_Z(D-E)\longrightarrow
 \mathcal O_Z(D)\longrightarrow\mathcal O_E(D)\longrightarrow0 .
\]
Thus $\chi_E(D)=\chi_Z(D)-\chi_Z(D-E)$. Since $j(D)=0$ and
$j(D-E)=j(-E)$, subtracting the identity for $D=0$ cancels the Chern
term and the two terms depending only on the residue in
\eqref{eq:sec-singular-rr}. The cubic difference is
$\bigl(D^3-(D-E)^3+(-E)^3\bigr)/6$, and the remaining correction is
$-j^2 T^2(V_{D-E}-V_{-E})/(2d^2)$. This proves
\eqref{eq:sec-surface-rr}, including the sign.

A nonzero section of $\mathcal O_E(D)$ gives an effective Cartier
divisor, possibly empty, of nonnegative $A$-degree; this proves the
first vanishing. For the second, choose $n$ large so that $nA$ is very
ample and $H^2(E,\mathcal O_E(D+nA))=0$ by Serre vanishing. A general
member of $|nA|$ cuts out an integral Cartier curve $J$ on $E$: Bertini
gives irreducibility and generic reducedness, an integral surface is
Cohen--Macaulay in codimension one, and its non-Cohen--Macaulay locus is
closed and finite, so the general section avoids it and $J$ has no
embedded points.

Write $p_a(J)=1-\chi(\mathcal O_J)$. The ideal sequence of $J$ on $E$
and \eqref{eq:sec-surface-rr} with $D=-nA$ give
\begin{align*}
 2p_a(J)-2
  &=2\bigl(\chi_E(-nA)-\chi_E(0)\bigr)\\
  &=n^2 EA^2+nE^2A+n(j^2/d^2)T^2 V_A .
\end{align*}
On the other hand $\deg\mathcal O_J(D+nA)=nEAD+n^2 EA^2$, and this
degree exceeds $2p_a(J)-2$, since their difference is
\[
 -n\bigl(AE(E-D)+(j^2/d^2)T^2 V_A\bigr)>0
\]
by \eqref{eq:sec-products} and ampleness of $A$. The integral curve $J$
is Cohen--Macaulay, and its dualizing sheaf is torsion-free of rank one
with degree $2p_a(J)-2$ by duality, where the degree of a rank-one
torsion-free sheaf is its Euler characteristic minus $\chi(\mathcal O_J)$.
A nonzero map $\mathcal O_J(D+nA)\to\omega_J$ would be injective with
finite-length cokernel, contradicting the degree inequality. Curve
duality gives $H^1(J,\mathcal O_J(D+nA))=0$. The sequence
\[
 0\longrightarrow\mathcal O_E(D)\longrightarrow
 \mathcal O_E(D+nA)\longrightarrow\mathcal O_J(D+nA)
 \longrightarrow0
\]
now yields the required vanishing. The choice of $n$ is local to this
argument; in particular $n$ may depend on $E,A,D$, and the argument
applies to nonnormal $E$.
\end{proof}

\begin{lemma}\label{lem:sec-no-escape}
With the fixed data of Lemma~\ref{lem:fixed-plane}, no subsequence of
prime surfaces $E_i\subset Z_i$ can satisfy
\[
 n_i=\|V_{E_i}\|\to\infty,\qquad V_{E_i}/n_i\to e,
 \qquad h^2e=0 .
\]
\end{lemma}
\begin{proof}
We identify Cartier classes on $Z_i$ with their pullbacks to $W$,
including the ample rational class $a_i$. Write $v_i=V_{E_i}$. If such
a sequence existed, then $he^2<0$ by the signature $(1,1)$ on $W$,
since $h^2e=0$, $F'(h)>0$ and $\|e\|=1$. For fixed $u>0$ put
$x=e/4+uh$ and choose $D_i\in\Lambda$ with $\|D_i-n_i x\|$ bounded by
the diameter of a fixed fundamental parallelogram. By
Lemma~\ref{lem:weil-descent} these are Cartier classes on the respective
targets. Then
\[
 \frac{a_i v_iD_i}{n_i^2}\longrightarrow\frac{he^2}4,\qquad
 \frac{a_i v_i(v_i-D_i)}{n_i^2}\longrightarrow\frac{3he^2}4 .
\]
Both limits are negative, so applying
Lemma~\ref{lem:sec-surface-vanishing} with an ample Cartier multiple of
$a_i$ gives $\chi_{E_i}(D_i)\le0$ for all large $i$.

On the other hand, uniformly in $i$ and in an integral Weil divisor $B$,
Proposition~\ref{prop:sec-weil-rr} gives
\[
       \left|\chi_{Z_i}(B)-G(V_B)/6\right|
                   \le C(1+\|V_B\|),
\]
since $d$ is fixed, $0\le j<d$, and $c'$ and $T^2(-)$ are fixed linear
forms. Apply this estimate to $D_i$ and $D_i-E_i$; their pullbacks have
norm $O_u(n_i)$. Hence
\begin{align*}
 \lim_i \frac{\chi_{E_i}(D_i)}{n_i^3}
 &=\frac{G(x)-G(x-e)}6\\
 &=\frac{G(e)}6+\frac{ex^2-e^2x}{2}
   =\frac7{96}G(e)-\frac u4he^2 .
\end{align*}
Here the coefficient of $u^2$ is $h^2e/2=0$ and $1/6+1/32-1/8=7/96$.
Choose $u$ large enough to make the right side positive and keep it
fixed as $i$ tends to infinity. This contradicts the two vanishings.
\end{proof}

\subsection{A bounded moving part on the original threefolds}
\label{sec:sec-moving}
We complete the proof of Theorem~\ref{thm:all-nonsplit-secants}. The
remaining steps separate the estimate that must be uniform over all
models from a perturbation made on each individual $Y_i$.

\medskip
\noindent\emph{A uniform mixed intersection bound.}
Let $\mathcal P_i$ be the closure in the unit circle of $W$ of the
directions $V_E/\|V_E\|$ of primes on $Z_i$. These are defined because
$a_i^2V_E>0$ by ampleness downstairs. Pass to a Hausdorff limit
$\mathcal P$ as in the proof of Theorem~\ref{thm:unconditional-hessian};
then $h^2e\ge0$ on $\mathcal P$. At most one of the two unit vectors on
the line $h^2e=0$ belongs to $\mathcal P$: otherwise on each $Z_i$ we
could choose two primes whose directions tend to those opposite vectors,
each sequence would have bounded norm by Lemma~\ref{lem:sec-no-escape},
and since their classes lie in the fixed lattice $d^{-1}\Lambda$ we
could fix both on a subsequence, whereas two opposite classes up to
positive scale cannot both have positive $a_i^2$-degree.

If there is one such direction $e_0$, choose $v\in W$ with $hve_0>0$ by
nondegeneracy of $q'_h|_W$. Then $hv(-)$ is positive near $e_0$, and
$h^2(-)$ has a positive minimum on the compact complement of that
neighbourhood in $\mathcal P$ if the complement is nonempty. Thus
$(h+\epsilon v)h(-)$ is strictly positive on $\mathcal P$ for all
sufficiently small $\epsilon>0$; if there is no such direction, use
$v=0$. As $F'(h)>0$, we may approximate $h+\epsilon v$ by a rational
class in $W$ and scale it into $\Lambda$. By compactness, Hausdorff
convergence and $a_i\to h$, the resulting single $D\in\Lambda$ and some
$\delta>0$ satisfy, for every large $i$,
\begin{equation}\label{eq:sec-margin}
 D^3,D^2a_i,Da_i^2>0,\qquad Da_iV_E\ge\delta\|V_E\|
                     \quad\text{for all primes }E\subset Z_i .
\end{equation}
We use $D$ both for a Cartier representative on each $Z_i$ and for its
fixed pullback class in $W$.

\medskip
\noindent\emph{Bigness on the smooth model.}
Fix a sufficiently large $i$ and suppress it on $p,Y,Z,S$. For a prime
$\widetilde E\ne S$ on $Y$ let $E=p_*\widetilde E$. Then
$V_E=\widetilde E+v_E S$ with $v_E\ge0$, since $dE$ is effective
Cartier. For any ample $B$ on $Y$ we have
\[
 0\le v_E\le \frac{B^2V_E}{B^2S},\qquad
 \|\widetilde E\|\le C_Y\|V_E\| .
\]
The second inequality follows from the first by taking the dual norm of
$B^2(-)$ and using $B^2S>0$. By \eqref{eq:sec-products},
$Da_i\widetilde E=Da_iV_E$. For positive rational $\epsilon,\eta$ put
\[
             D_\epsilon=D-\epsilon S,\qquad
             H_\eta=a_i-\eta S
\]
on $Y$. For all sufficiently small parameters the three scalar tests in
\eqref{eq:sec-margin} persist and
$\|D_\epsilon H_\eta-Da_i\|_*<\delta/(2C_Y)$ in the dual norm. This
gives $D_\epsilon H_\eta\widetilde E\ge\delta\|V_E\|/2$ simultaneously
for all $\widetilde E\ne S$. Moreover $H_\eta$ is ample for small
$\eta>0$, since $-S$ is relatively ample and $a_i$ comes from an ample
class downstairs.

For the omitted prime, \eqref{eq:sec-products} gives
\[
 D_\epsilon H_\eta S
   =-\epsilon S^2a_i-\eta S^2D+\epsilon\eta S^3 .
\]
This equals $9\epsilon\eta$ for the plane. For the ruling the
coefficient $-S^2a_i=2\deg_C a_i$ is positive, so we fix a small
$\epsilon>0$ first and then take $\eta$ sufficiently small.
Lemma~\ref{lem:lorentz-big} with a very ample multiple of $H_\eta$
shows that $D_\epsilon$ is big; thus $D=D_\epsilon+\epsilon S$ is big
on $Y$. The constants $C_Y,\epsilon,\eta$ may depend on the member,
while the class $D$ and the constant $\delta$ in \eqref{eq:sec-margin}
remain fixed.

\medskip
\noindent\emph{The moving part.}
Apply \cite[Corollary~1.4]{BirkarPol} on the smooth threefolds $Y_i$ to
the big integral class $D$; the same positive integer $m$ works on every
member. Write
\[
                  |mD|=R_i+|M_i| \quad\text{on }Y_i .
\]
Here $R_i$ is the fixed part and $|M_i|$ is movable and gives a
birational map. Choose a member $M_i$ with no component $S_i$ and let
$P_i=p_{i*}M_i$. Then $M_i$ is the strict transform of $P_i$ and
\[
               V_{P_i}=M_i+u_i S_i,\qquad u_i\ge0 ,
\]
since $dP_i$ is effective Cartier. By linearity, \eqref{eq:sec-margin}
holds for effective Weil divisors with the same lower bound, using the
triangle inequality. Also $Da_i S_i=0$ and $Da_i R_i\ge0$ by applying
the estimate to the nonexceptional components. We obtain
\[
 \delta\|V_{P_i}\|\le Da_iV_{P_i}=Da_i M_i
                          \le mD^2a_i=O(1).
\]
To control the remaining coefficient, transfer $|M_i|$ to $X_i$ by
strict transform. The identification of prime divisors and rational
functions preserves the absence of a fixed component, and the map is
still birational on a dense open set. Its class on $X_i$ is therefore
big and movable. On this original model $s$ is nonnegative on the
movable cone, and since $s(T)=t>0$,
\[
              0\le u_i\le s(V_{P_i})/t .
\]
Thus $M_i=V_{P_i}-u_iT$ lies in a bounded subset of $L$. Only finitely
many pairs $(F(M_i),c(M_i))$ on the original models occur, and Wilson's
criterion \cite[Proposition~1.1]{Wilson} contradicts the choice of
pairwise distinct deformation components. This completes the proof of
Theorem~\ref{thm:all-nonsplit-secants}.
\hfill$\square$

\section{Proof of the finiteness theorem}\label{sec:main-proof}
\begin{theorem}\label{main-thm}
Let $M$ be a closed oriented simply connected smooth six-manifold
with ${b_2(M)\ge3}$. If $F_M$ is geometrically reducible, then
$\mathcal C(M)$ is finite.

More generally, fix a free integral lattice $L$ of rank $r\ge3$, a
geometrically reducible cup cubic $F$ and a second Chern functional
$c\in L^\vee$. Then the simply connected strict Calabi--Yau threefolds
realizing $(L,F,c)$ have only finitely many deformation types. If
$r\ge4$ and $F=\ell Q$ with $Q|_{\ker\ell}$ nondegenerate, it suffices
to fix $(L,F)$.
\end{theorem}
\begin{proof}
Assume first that $(L,F,c)$ is realized. Apply
Proposition~\ref{prop:intro-classes} to each of the finitely many
orientations of the factors. For three linear factors use
Theorem~\ref{thm:three-linear}. For a unique linear factor use the
rational normal forms of Section~1: a negative definite restriction is
covered by Theorem~\ref{thm:definite}, and a degenerate one by
Theorem~\ref{thm:tangent-full}. For a nondegenerate indefinite
restriction apply Theorem~\ref{thm:lorentz-chern-axis} in rank at least
four and Theorem~\ref{thm:all-nonsplit-secants} in rank three. Each case
gives finitely many unmarked deformation types. When $r\ge4$ and the
restriction is nondegenerate, the only two theorems needed,
Theorems~\ref{thm:definite} and \ref{thm:lorentz-chern-axis}, are
uniform in $c$.

Finally, if $\mathcal C(M)$ is nonempty, an orientation-preserving
diffeomorphism identifies the cup cubic of each representative with
$F_M$. For the underlying real tangent bundle,
\[
 p_1(T_M)=c_1(T_X)^2-2c_2(T_X)=-2c_2(T_X)
\]
under this identification. Thus the same integral functional
$c_M(x)=-\langle p_1(T_M)\smile x,[M]\rangle/2$ occurs for every
representative. Since $M$ is simply connected, the numerical assertion
applied to $(L_M,F_M,c_M)$ proves the finiteness of $\mathcal C(M)$.
\end{proof}

\end{document}